\documentclass[11pt]{article}
\usepackage[margin=1in]{geometry}
\usepackage{amsmath,amssymb,amsthm,mathtools,microtype,hyperref}
\hypersetup{colorlinks=true,linkcolor=blue,citecolor=blue,urlcolor=blue}
\newtheorem{theorem}{Theorem}[section]
\newtheorem{lemma}[theorem]{Lemma}
\newtheorem{proposition}[theorem]{Proposition}
\newtheorem{corollary}[theorem]{Corollary}
\theoremstyle{definition}\newtheorem{definition}[theorem]{Definition}
\theoremstyle{remark}\newtheorem{remark}[theorem]{Remark}
\newcommand{\Z}{\mathbb Z}\newcommand{\Q}{\mathbb Q}\newcommand{\im}{\operatorname{im}}\newcommand{\coker}{\operatorname{coker}}

\title{Minimality and Finiteness under Ribbon Homology Cobordism}
\author{Narges Bagherifard, Neda Bagherifard}
\newcommand{\Addresses}{{
		\bigskip
		\footnotesize
		\noindent Narges Bagherifard\\
		Beijing International Center for Mathematical Research, Peking University, China\\
		E-mail address: \texttt{n.bagherifard@gmail.com}
        
        \bigskip
		\footnotesize
		\noindent Neda Bagherifard\\[-1pt]
		School of Mathematics, Georgia Institute of Technology, Atlanta, GA, 30332-0160 USA\\[-1pt]
		E-mail address: \texttt{nbagherifard3@gatech.edu}
}}
\date{}
\begin{document}\maketitle
\begin{abstract}
We prove that zero surgery on every nontrivial torus knot is minimal under both ribbon rational and ribbon integral homology cobordism. In fact, every ribbon rational homology cobordism whose outgoing boundary is the zero surgery on a nontrivial torus knot is an integral homology cobordism. We give examples of ribbon-minimal knots whose zero surgeries have distinct predecessors under ribbon rational homology cobordism, and even under ribbon integral homology cobordism. Also, for closed fibered three-manifolds, we show that if \(W:N\to M\) is a ribbon integral homology cobordism between closed surface bundles with compatible fibrations of positive genus, then the monodromy of \(M\) compresses to the monodromy of \(N\). It follows that each closed fibered three-manifold has only finitely many integral predecessors up to oriented homeomorphism. 
\end{abstract}

\section{Introduction}\label{sec:introduction}
A ribbon concordance from a knot \(J\) to a knot \(K\) is a smooth annulus \(C\subset S^3\times[0,1]\) with
\[
\partial C=(J\times\{0\})\sqcup(K\times\{1\}),
\]
such that the height function on \(C\) has no local maxima. Write \(J\le_r K\) if there is a ribbon concordance from \(J\) to \(K\). This relation is reflexive, by the product annulus, and transitive, by stacking concordances. Gordon introduced ribbon concordance \cite{G81}, and Agol proved that it defines a partial order on knots in \(S^3\) \cite{A22}. For links, the analogous relation is strong ribbon concordance, given by a disjoint union of ribbon annuli pairing the components at the two ends. Dunkerley proved that strong ribbon concordance defines a partial order on links in \(S^3\) \cite{D26}. 

A knot \(J\) is a \emph{predecessor} of \(K\) if \(J\le_r K\). The knot \(K\) is \emph{ribbon-minimal} if every predecessor of \(K\) is isotopic to \(K\). Using Floer-theoretic techniques
and information about fixed points of monodromies, Baldwin
and Sivek proved that every knot in \(S^3\) has only finitely
many hyperbolic fibered predecessors \cite[Theorem~1.2]{BS25}.
Baldwin, Hanselman, and Sivek removed the hyperbolicity
restriction \cite[Theorem~1.2]{BHS26}. In particular, every
fibered knot has only finitely many predecessors up to isotopy
\cite[Corollary~1.3]{BHS26}. Agol and Ren independently proved
this latter result using the relationship between ribbon
concordance and compression of monodromies
\cite[Theorems~1.6--1.7]{AR26}. Gordon gave a sufficient criterion for ribbon-minimality and proved that every torus knot is ribbon-minimal \cite[Theroem 1.3]{G81}.

There is an analogous partial order on closed, connected, oriented \(3\)-manifolds. More generally, let \(N\) and \(M\) be compact oriented \(3\)-manifolds, possibly with boundary, and let \(\Bbbk=\mathbb Z\) or \(\mathbb Q\). A ribbon \(\Bbbk\)-homology cobordism from \(N\) to \(M\) is a smooth oriented cobordism \(W:N\to M\), with corners along the boundary if needed, obtained from \(N\times[0,1]\) by attaching only \(1\)- and \(2\)-handles, such that both boundary inclusions induce isomorphisms on homology with \(\Bbbk\)-coefficients. The exterior of a ribbon concordance is a ribbon integral homology cobordism between knot exteriors. Write $N\le_{\Bbbk}M$ if there is a ribbon $\Bbbk$-homology cobordism from $N$ to $M$.

Ribbon homology cobordisms impose constraints on fundamental groups, character varieties, and instanton and Heegaard Floer homology \(\cite{DLVVW22}\).
Daemi, Lidman, Vela-Vick, and Wong conjectured that $\leq_{\mathbb{Q}}$ is antisymmetric for closed \(3\)-manifolds \cite[Conjecture~1.1]{DLVVW22} (products and gluing give reflexivity and transitivity). Friedl, Misev and Zentner established the homeomorphism conclusion for irreducible manifolds \cite{FMZ25}. Ghanem proved the oriented conclusion for all closed connected oriented three-manifolds \cite{G26}. 
Thus both $\le_\Q$ and its subrelation $\le_\Z$ are partial orders on oriented diffeomorphism classes, using uniqueness of smooth structures in dimension three.

A \(3\)-manifold \(M\) is called \emph{minimal over \(\Bbbk\)} if \(N\le_\Bbbk M\) implies that \(N\) is orientation-preservingly diffeomorphic to \(M\). We   ask whether ribbon-minimality of a knot \(K\) implies minimality of its zero surgery \(M_K=S^3_0(K)\). Studying the minimality of \(M_K\) is related to the slice–ribbon conjecture, which asserts that every smoothly slice knot is ribbon.

\begin{lemma}
If $K$ is a nontrivial smoothly slice knot and $M_K$ is minimal over $\Z$ or $\Q$, then $K$ is a counterexample to the slice--ribbon conjecture.
\end{lemma}
\begin{proof}
If $K$ were ribbon, puncturing a ribbon disk at a minimum would give $U\le_r K$, where $U$ is the unknot. Fill the concordance exterior along the preferred longitudes by $D^2\times S^1\times I$. The concordance framing restricts to the zero framing at both ends. Relative Mayer--Vietoris gives integral homology equivalences at both ends, since the added piece and the gluing region are products. The relative handles of the exterior attach away from the filling and have indices one and two. Thus $S^1\times S^2=M_U\le_\Z M_K$. Minimality over either ring forces $M_K\cong S^1\times S^2$, contradicting Gabai's Property R theorem \cite{G87}.
\end{proof}

We give a sufficient condition for a closed fibered \(3\)-manifold to be minimal under ribbon integral homology cobordism in terms of its monodromy.

\begin{theorem} \label{criterion}
Let \(M\) be a closed oriented surface bundle over \(S^1\) with fiber \(F_M\) of positive genus and monodromy \(h_M:F_M\to F_M\). 
If the characteristic polynomial of
\[
(h_M)_*:H_1(F_M;\mathbb Q)\to H_1(F_M;\mathbb Q)
\]
is square-free over \(\mathbb Q\) and every irreducible factor is reciprocal, then \(M\) is minimal under ribbon integral homology cobordism.
\end{theorem}

We apply this criterion to prove that zero surgery on any nontrivial torus knot is minimal under ribbon integral homology cobordism.
\begin{corollary}\label{integral}
Zero surgery on a nontrivial torus knot is minimal under ribbon integral homology cobordism.
\end{corollary}
In fact, every ribbon rational homology cobordism ending at the zero surgery on a nontrivial torus knot is an integral homology cobordism.
\begin{theorem}\label{main}
Let $p,q>1$ be coprime and $M=S^3_0(T_{p,q})$. Every ribbon rational homology cobordism $W:N\to M$ is an integral homology cobordism, and $N$ is orientation-preservingly diffeomorphic to $M$. The same conclusions hold for the mirror torus knot.
\end{theorem}
The minimality result also extends to certain cables of torus knots.
\begin{corollary}\label{Cables of torus knots}
Let \(K=C_{p,q}(T_{a,b})\), where \(a,b,p,q>1\), \(\gcd(a,b)=\gcd(p,q)=1\), and the cable has winding number \(p\). Suppose that $\gcd(q,a)=1$ or $\gcd(q,b)=1.$
Then \(M_K=S^3_0(K)\) is minimal under ribbon rational homology cobordism, and hence under ribbon integral homology cobordism.
\end{corollary}

We provide examples to show that zero surgery does not preserve ribbon-minimality of knots in general.  Let $J=T_{2,3}$ and let $Q_1$ denote the twisted Mazur pattern in the convention of \cite{PW23}.

\begin{proposition}\label{cable-example}
Let $J=T_{2,3}$ and let $K=C_{2,1}(J)$ be its $(2,1)$-cable. Then $K$ is ribbon-minimal, but
\[
M_J\le_\Q M_K,\qquad M_J\not\cong M_K.
\]
Nevertheless, \(M_K\) is minimal under ribbon integral homology cobordism.
\end{proposition}

\begin{proposition}\label{integral-example}
The knot $K=Q_1(T_{2,3})\#(-9_{42})$ is ribbon-minimal, whereas its zero surgery is not minimal under ribbon integral homology cobordism.
\end{proposition}

We next study the predecessors of a fixed closed surface bundle \(M\). Let \(f_M:M\to S^1\) be a bundle projection with fiber \(F_M\) and monodromy \(h_M:F_M\to F_M\), and let \(W:N\to M\) be a ribbon integral homology cobordism. By Sun’s theorem, \(N\) is also fibered \(\cite{S26}\). Choose a fibration \(f_N:N\to S^1\) compatible with \(f_M\) through \(W\), in the sense that their cohomology classes extend to a common class on \(W\) (see Lemma \ref{lem:primitive}), and denote its fiber and monodromy by \(F_N\) and \(h_N:F_N\to F_N\). 

Recall that a \emph{compression body} \(C\) is a compact
oriented \(3\)-manifold obtained from \(F\times[0,1]\),
where \(F\) is a closed connected oriented surface, by
attaching \(2\)-handles along a collection of pairwise
disjoint simple closed curves in \(F\times\{0\}\) and
possibly capping off spherical boundary components with
\(3\)-balls. The surface \(\partial_+C=F\times\{1\}\)
is called the \emph{positive boundary}, and the remaining
boundary \(\partial_-C\) is called the \emph{negative boundary}.
We say that a surface homeomorphism \(h_M:F_M\to F_M\)
\emph{compresses to} a surface homeomorphism
\(h_N:F_N\to F_N\) if there exists a compression body \(C\)
with \(\partial_+C=F_M\) and \(\partial_-C=F_N\), and a
homeomorphism \(\Phi:C\to C\) such that
\[
\Phi|_{\partial_+C}=h_M,\qquad
\Phi|_{\partial_-C}=h_N.
\]

\begin{theorem}\label{prop:main}
Let \(W:N\to M\) be a ribbon integral homology cobordism
between closed oriented surface bundles with compatible
fibrations and positive-genus fibers \(F_N,F_M\).
Then \(h_M\) compresses to \(h_N\).
\end{theorem}

Combining this theorem with Agol–Ren’s finiteness theorem for compressions of surface homeomorphisms \cite[Corollary~1.10]{AR26} gives the following corollary.

\begin{corollary}\label{cor:finite}
For a fixed connected closed oriented fibered $3$-manifold $M$, there
are finitely many oriented homeomorphism types of connected closed
oriented $3$-manifolds $N$ admitting a ribbon integral homology
cobordism $N\to M$. In particular, the minimal predecessors form a finite set.
\end{corollary}

In particular, every descending chain starting at $M$ stabilizes, and every predecessor lies above a minimal one.

The paper is organized as follows. Sections~\ref{sec:fibers}--\ref{sec:torsion} review the relevant facts about fibered manifolds, cyclic covers, Alexander polynomials, and Reidemeister torsion. Sections~\ref{sec:integral} and~\ref{sec:rational} prove Theorems \ref{criterion} and \ref{main}, and Corollaries \ref{integral} and \ref{Cables of torus knots}. Section~\ref{sec:examples} proves Propositions \ref{cable-example} and \ref{integral-example}. Section~\ref{sec:compression} proves Theorem \ref{prop:main} and Corollary \ref{cor:finite}. 

\textbf{Acknowledgment.} The first author thanks the Beijing International Center for Mathematical Research (BICMR) for its  hospitality during the visit in which this work was carried out. The second author would like to thank Jennifer Hom, Tye Lidman, Robert Lipshitz, and Ian Zemke for their helpful suggestions. This work was inspired by a talk given by Gary Dunkerly. 

\textbf{AI disclosure.}  GPT-6 Astra assisted with the research and preparation of this paper.
Theorem~\ref{criterion} was motivated by Gordon's work \cite{G81},
and the model helped develop the proofs of Theorems~\ref{criterion}
and~\ref{main}. It also suggested the examples in
Section~\ref{sec:examples}. The proof of Theorem~\ref{prop:main}
adapts an argument of Casson--Gordon \cite{CG83}, with the model
assisting in the development of the adaptation. It also helped prepare
an initial draft of the paper. The authors revised the exposition
and arguments and take responsibility for the final manuscript.

\section{Fibers, cohomology classes and cyclic covers}\label{sec:fibers}
In this section, we review standard facts about covering spaces, focusing on the infinite cyclic covers associated to fibered classes and on their restrictions to the boundary of a cobordism.
Let $Y$ be a closed, connected, oriented three-manifold, and let $u\in H^1(S^1;\Z)$ be the positive generator. A class $\psi\in H^1(Y;\Z)$ is fibered if $\psi=f^*u$ for a surface bundle projection $f:Y\to S^1$. A class in $H^1(Y;\Q)$ is fibered if it is a positive rational multiple of the image of an integral fibered class.
The canonical identification
\[
H^1(Y;\Z)\cong\operatorname{Hom}(\pi_1(Y),\Z)
\]
sends a class $\psi$ to the homomorphism $[\gamma]\mapsto\langle\psi,[\gamma]_{\mathrm{ab}}\rangle$, where $[\gamma]_{\mathrm{ab}}\in H_1(Y;\Z)$ is the homology class of the loop. This uses the abelianization of $\pi_1(Y)$ and the universal coefficient theorem. We use $\psi$ also for the corresponding homomorphism. An integral class is primitive if this homomorphism is surjective. When $\psi=f^*u$, the homomorphism is $f_*$ under the identification $\pi_1(S^1)\cong\Z$. The homotopy exact sequence of the bundle shows that surjectivity of $f_*$ implies that the fiber is connected.
We use Sun's fibering-transfer theorem \cite[Theorem 1.1]{S26}: if $W:N\to M$ is a ribbon rational homology cobordism, every fibered rational class $\phi_M\in H^1(M;\mathbb{Q})$ corresponds to a fibered rational class $\phi_N\in H^1(N;\mathbb{Q})$. 

\begin{lemma}\label{lem:primitive}
Let $W:N\to M$ be a ribbon integral homology cobordism between
connected, closed, oriented $3$-manifolds. Suppose that
$\phi_M\in H^1(M;\mathbb Z)$ is a primitive fibered class. Then
there is a unique primitive class $\phi\in H^1(W;\mathbb Z)$ with
$i_M^*\phi=\phi_M$. Moreover,
\[
\phi_N:=i_N^*\phi\in H^1(N;\mathbb Z)
\]
is a primitive fibered class. Consequently, $N$ admits a fibration
over $S^1$ with connected fiber whose class is $\phi_N$.
\end{lemma}

\begin{proof}
Since $W$ is an integral homology cobordism, both inclusion maps
$i_M:M\hookrightarrow W$ and $i_N:N\hookrightarrow W$ induce
isomorphisms on integral homology. By the universal coefficient
theorem they induce isomorphisms
\[
H^1(M;\mathbb Z)\xleftarrow[\cong]{\,i_M^*\,}
H^1(W;\mathbb Z)\xrightarrow[\cong]{\,i_N^*\,}
H^1(N;\mathbb Z).
\]
Set $\phi=(i_M^*)^{-1}(\phi_M)$ and $\phi_N=i_N^*\phi$.
Since these maps are isomorphisms of integral abelian groups, they
preserve primitive elements; hence $\phi$ and $\phi_N$ are both
primitive. Sun's theorem \cite[Theorem 1.1]{S26}, applied after
extension of coefficients to $\mathbb Q$, asserts that $\phi_N$ is
fibered as a rational class. Since it is already primitive integral,
it is the class of a fibration with connected fiber.
\end{proof}
Let \(W:N\to M\) be a ribbon rational homology cobordism. The ribbon condition implies that \((i_M)_*:H_1(M;\mathbb Z)\to H_1(W;\mathbb Z)\) is surjective, and its kernel is finite since it is an isomorphism over \(\mathbb Q\). The universal coefficient theorem therefore gives an isomorphism
\[
i_M^*:H^1(W;\mathbb Z)\xrightarrow{\cong}H^1(M;\mathbb Z).
\]
Thus every primitive fibered class \(\phi_M\in H^1(M;\mathbb Z)\) extends uniquely to a primitive class \(\phi\in H^1(W;\mathbb Z)\). By Sun’s theorem \cite[Theorem~1.1]{S26}, the corresponding class on \(N\) has the form
\[
\phi_N=i_N^*\phi=m\psi_N,
\]
where \(\psi_N\in H^1(N;\mathbb Z)\) is a primitive fibered class and \(m\in\mathbb Z_{>0}\). If \(W\) is an integral homology cobordism, then \(m=1\).

\begin{definition}
Let $Z$ be a connected manifold and let $\psi\in H^1(Z;\Z)$ be primitive. The connected covering space $Z_\psi\to Z$ corresponding to the subgroup
\[
\ker\bigl(\psi:\pi_1(Z)\to\Z\bigr)
\]
is called the \emph{infinite cyclic cover associated to $\psi$}. Its deck group is $\pi_1(Z)/\ker\psi\cong\Z$. Write $t$ for the generator corresponding to $1\in\Z$. A loop in $\pi_1(Z)$ lifts to a closed loop exactly when its $\psi$-value is zero. For $Z=W$ we denote this cover by $X\to W$.
\end{definition}
Let $f:Y\to S^1$ be a surface bundle representing a primitive fiber class $\psi\in H^1(Y;\mathbb{Z})$, with connected fiber $F$. Write it as a mapping torus
\[
Y=(F\times[0,1])/((x,1)\sim(h(x),0)),
\]
where $h:F\to F$ is the monodromy. The homomorphism $\psi=f_*:\pi_1(Y)\to\Z$ counts how many times a loop travels around the base circle $S^1$.
To obtain the associated cyclic cover, unwrap the base circle into the real line: pull back the bundle along $\mathbb R\to S^1$, $s\mapsto e^{2\pi i s}$. The resulting space is
\[
Y_\psi=\{(y,s)\in Y\times\mathbb R:f(y)=e^{2\pi i s}\}.
\]
Projection to $\mathbb R$ makes this a bundle with fiber $F$. Since $\mathbb R$ is contractible, this bundle is trivial, giving $Y_\psi\cong F\times\mathbb R$. 
A loop \(\gamma\) in \(Y\) lifts to a closed loop in this cover exactly when the map \(f\circ\gamma:S^1\to S^1\) has degree zero, equivalently when \(\psi([\gamma])=0\). Thus this is the cover corresponding to \(\ker\psi\). In the product coordinates on $F\times\mathbb R\cong Y_\psi$ for which the covering projection is $q(x,n+u)=[h^n(x),u]$ for $n\in\Z$ and $0\le u<1$, the positive deck generator and its inverse are
\[
t(x,s)=(h^{-1}(x),s+1),
\qquad
t^{-1}(x,s)=(h(x),s-1).
\]

For the infinite cyclic cover \(p:X=W_\phi\to W\) associated to a primitive class \(\phi\in H^1(W;\mathbb Z)\), write
\[
N'=p^{-1}(N),\qquad M'=p^{-1}(M)
\]
for the full preimages of the incoming and outgoing boundaries, respectively. The components of \(N'\) are determined by the divisibility of the restriction of \(\phi\) to \(N\).

\begin{lemma}\label{lem:incoming-cyclic-cover}
If \(\phi_N=i_N^*\phi=m\psi_N\) with \(\psi_N\) primitive and \(m\geq1\), then \(N'\) consists of \(m\) copies of \(N_{\psi_N}\), permuted cyclically by \(t\).
\end{lemma}
\begin{proof}
Choose a point $n\in N$ and one lift $x\in X$. Every component of $N'$ contains a lift of $n$, since a path in $N$ from the projection of any point to $n$ lifts within that component.  The lifts of \(n\) are \(t^j x\), \(j\in\mathbb Z\). A path in \(N'\) from \(t^j x\) to \(t^k x\) projects to a loop \(\gamma\) in \(N\) with \(k-j=m\psi_N(\gamma)\). Conversely, lifting any loop \(\gamma\) from \(t^j x\) ends at \(t^{j+m\psi_N(\gamma)}x\). Since \(\psi_N\) is onto, the possible differences \(k-j\) are exactly the multiples of \(m\). Thus the two lifts lie in the same component exactly when \(j\equiv k\pmod m\). This gives $m$ components, on which $t$ acts by adding one modulo $m$. The stabilizer of each component is generated by $t^m$. Its restriction generates the deck group of that component over $N$, since it acts transitively on the lifts of $n$ in the component.

A loop in $N$ lifts closed exactly when $m\psi_N(\gamma)=0$, so each component corresponds to $\ker(m\psi_N)=\ker\psi_N$. When $\psi_N$ is fibered, the pullback to $\mathbb R$ described above identifies this connected cover with $F_N\times\mathbb R$.
\end{proof}

Set $\Lambda=\Z[t,t^{-1}]$, $R=\Q[t,t^{-1}]$, and $K=\Q(t)$. Here $K$ is the field of fractions, consisting of quotients of polynomials with rational coefficients. Multiplication by $t$ on chains means application of the deck transformation.

\section{Monodromy and the Alexander polynomial}\label{sec:alexander}
Fix a surface bundle projection $f:Y\to S^1$ with closed connected fiber $F$ of genus $g$. Let $\psi\in H^1(Y;\Z)$ be its primitive fibered class and let $h:F\to F$ be its monodromy. Put $V=H_1(F;\Z)$ and $H=h_*:V\to V$. Define the \emph{monodromy polynomial of $Y$}
\[
\Delta_{Y,\psi}(t)=\det(tI-H),
\]
where the determinant is taken on $V\otimes_{\Z}\Q$. We write $\Delta_Y$ when $\psi$ is fixed. Different fibered classes on the same manifold can give different polynomials. Since $H\in\operatorname{GL}(V)$, the polynomial has integer coefficients, is monic of degree $2g$, and has nonzero constant term. Its breadth, the difference between its largest and smallest exponents, is $2g$. 

The $\Lambda$-module
\[
\mathcal A_{Y,\psi}:=H_1(Y_\psi;\Z),\qquad t\cdot v=t_*v,
\]
is called the \emph{Alexander module associated to $\psi$}. In the coordinates of Section~\ref{sec:fibers}, $Y_\psi\cong F\times\mathbb R$ and $t(x,s)=(h^{-1}(x),s+1)$. Under the resulting identification $H_1(Y_\psi;\Z)\cong V$, the action is $t\cdot v=H^{-1}v$. Thus there is an exact sequence of $\Lambda$-modules
\[
\Lambda\otimes_{\Z} V
\xrightarrow{\ tI-H^{-1}\ }
\Lambda\otimes_{\Z} V
\xrightarrow{\ \epsilon\ }
\mathcal A_{Y,\psi}\longrightarrow 0,
\qquad
\epsilon(t^j\otimes v)=H^{-j}v .
\]
For a $\Z$-basis $e_1,\ldots,e_{2g}$ of $V$, the columns of $tI-H^{-1}$ are the relations $te_j-H^{-1}e_j$. Modulo these relations, $t^j\otimes v\equiv 1\otimes H^{-j}v$ for every $j\in\Z$. For negative powers, this follows from $t^{-1}\otimes v\equiv 1\otimes Hv$. Hence every class has a representative $1\otimes v$, and $\epsilon(1\otimes v)=v$ makes that representative unique.

The \emph{order} of a finitely presented torsion $\Lambda$-module is the greatest common divisor of the maximal minors of size equal to the number of generators in a presentation, up to $\pm t^k$ \cite[Section~4.1]{M11}. Here there is a single such minor, so the order is represented by $\det(tI-H^{-1})$. Let \(\omega:V\times V\to\mathbb Z\) denote the algebraic intersection pairing, which is a symplectic form. Since the monodromy preserves orientation, the induced map \(H=h_*:V\to V\) is symplectic. Thus, if \(J\) denotes the matrix of \(\omega\) in a chosen basis, then $H^T JH=J$, so $H^{-1}=J^{-1}H^T J$. Consequently,
\[
\det(tI-H^{-1})=\det(tI-H^T)=\det(tI-H)=\Delta_{Y,\psi}(t).
\]
Reversing the deck generator makes $t$ act by $H$ and replaces $t$ by $t^{-1}$ in the order. Since \(H\) preserves the symplectic volume form \(\omega^g\), we have \(\det H=1\), and
\[
t^{2g}\Delta_{Y,\psi}(t^{-1})
=\det(I-tH)
=\det(tI-H^{-1})
=\Delta_{Y,\psi}(t).
\]
Thus substitution changes the polynomial by the Laurent unit $t^{-2g}$. For the zero surgeries considered here, $H^1(Y;\Z)\cong\Z$ and the only primitive classes are $\psi$ and $-\psi$, which correspond to these two generator choices.

\begin{lemma}\label{cap}
For a fibered knot $K$ with fiber $F$, zero surgery is the mapping torus of the capped surface $\overline F$, and its monodromy polynomial equals $\Delta_K$ up to a Laurent unit.
\end{lemma}
\begin{proof}
The fiber has one boundary component, the preferred longitude. Zero filling caps that boundary with a meridian disk in each fiber. Choose the knot monodromy to be the identity near the boundary and extend it by the identity on the disk. Attaching the disk quotients $H_1(F;\Z)$ by the class of $\partial F$. That class is already zero, being the boundary of the oriented surface chain. Thus $H_1(F;\Z)\to H_1(\overline F;\Z)$ is an isomorphism intertwining the monodromies. Their characteristic polynomials agree.
\end{proof}
For coprime $p,q>1$, the torus knot $T_{p,q}$ is fibered of genus $(p-1)(q-1)/2$. For $d\geq 1$, the monic polynomial $\Phi_d(t)$ whose roots are the primitive $d$th roots of unity is called the \emph{$d$th cyclotomic polynomial}. A polynomial $P(t)$ of degree $r$ is \emph{reciprocal} if $t^rP(t^{-1})=P(t)$. It is \emph{square-free over $\Q$} if each irreducible factor over $\Q$ occurs with multiplicity one.

\begin{lemma}\label{lem:torus-alexander}
Let $p,q>1$ be coprime. The normalized Alexander polynomial of $T_{p,q}$ is a square-free product of reciprocal cyclotomic polynomials:
\begin{equation}\label{torus}
\Delta_{T_{p,q}}(t)
=\frac{(t^{pq}-1)(t-1)}{(t^p-1)(t^q-1)}
=\prod_{\substack{d\mid pq\\d\nmid p,\ d\nmid q}}\Phi_d(t).
\end{equation}
Its expansion at $t=0$ is
\begin{equation}\label{initial}
\Delta_{T_{p,q}}(t)=1-t+O(t^2).
\end{equation}
\end{lemma}

\begin{proof}
By the cyclotomic polynomial theorem, $\Phi_d\in\Z[t]$ is irreducible over $\Q$. Grouping the roots of $t^n-1$ by their exact order gives
\[
t^n-1=\prod_{d\mid n}\Phi_d(t).
\]
Apply this identity to the standard torus-knot Alexander polynomial formula, the first equality of \eqref{torus}. The two copies of $\Phi_1$ in the numerator cancel the two in the denominator. Since $\gcd(p,q)=1$, no $d>1$ divides both $p$ and $q$. The remaining factors are precisely those indexed by $d\mid pq$ with $d\nmid p$ and $d\nmid q$. Each occurs once, and distinct indices have disjoint root sets. This proves square-freeness.

For $d>1$, set $r=\deg\Phi_d$ and $G(t)=t^r\Phi_d(t^{-1})$. For each root $\zeta$ of $\Phi_d$,
\[
G(\zeta^{-1})=(\zeta^{-1})^r\Phi_d(\zeta)=0.
\]
Since $\operatorname{ord}(\zeta^{-1})=\operatorname{ord}(\zeta)=d$, inversion permutes the primitive $d$th roots. Thus $G$ and $\Phi_d$ have the same $r$ distinct roots. For $d=2$, $\Phi_2(t)=t+1$. For \(d>2\), if \(\zeta\) is a primitive \(d\)th root of unity, then \(\zeta^{-1}\) is also primitive and is distinct from \(\zeta\). 
Hence the factors of \(\Phi_d(t)\) can be grouped into pairs
$(t-\zeta)(t-\zeta^{-1}).$
Each pair has constant term $(-\zeta)(-\zeta^{-1})=1.$
Hence $\Phi_d(0)=1$ for all $d>1$. This is the leading coefficient of $G$, so the two monic polynomials are equal. 

Finally, $p,q>1$ gives
\[
\frac{(1-t^{pq})(1-t)}{(1-t^p)(1-t^q)}
\equiv 1-t\pmod{t^2}
\]
in $\Z[[t]]$, which proves \eqref{initial}.
\end{proof}

\section{Relative handles and Reidemeister torsion}\label{sec:torsion}

\subsection{Reidemeister torsion of a based chain complex}\label{sec:based-torsion}
Let $(C_*,d)$ be a finite acyclic chain complex of finite-dimensional vector spaces over a field $L$, with an ordered basis $c_i$ of each $C_i$. Put $B_i=\im d_{i+1}$. Acyclicity gives $\ker d_i=B_i$ and hence a short exact sequence
\[
0\longrightarrow B_i\longrightarrow C_i\xrightarrow{d_i}B_{i-1}\longrightarrow0.
\]
Choose a basis $b_i$ of $B_i$ and lift the vectors of $b_{i-1}$ to a list $\widetilde b_{i-1}$ in $C_i$. The concatenation $(b_i,\widetilde b_{i-1})$ is a basis of $C_i$. For ordered bases $u$ and $v$, let $[u/v]$ denote the determinant of the matrix whose columns are the coordinates of $u$ in the basis $v$. Our convention is
\[
\tau(C_*,c_*)=\prod_i[\,b_i,\widetilde b_{i-1}/c_i\,]^{(-1)^{i+1}}\in L^\times.
\]
See \cite[Definition 3.1]{M11}. The \emph{reciprocal convention} uses the exponents \((-1)^i\) instead of \((-1)^{i+1}\), so the resulting torsion is \(\tau(C_*)^{-1}\).

Changing a lift adds a linear combination of the vectors of $b_i$ and leaves the determinant unchanged. Changing $b_i$ by a matrix $P$ multiplies the determinants in degrees $i$ and $i+1$ by $\det P$. The opposite exponents in these two degrees cancel the factors. Thus the torsion is independent of the auxiliary bases and lifts.

\paragraph{Complexes in two consecutive degrees.}
For an acyclic complex $0\to C_k\xrightarrow{B} C_{k-1}\to 0$, take $b_{k-1}=B(c_k)$ and lift it by $c_k$. The comparison determinants are $1$ in degree $k$ and $\det B$ in degree $k-1$. Thus
\[
\tau(C_*,c_*)=(\det B)^{(-1)^k}.
\]
In particular, degrees $(2,1)$ give $\det B$, and degrees $(3,2)$ give $(\det B)^{-1}$.

\paragraph{Multiplicativity.}
Let $0\to C'_*\to C_*\to C''_*\to0$ be a short exact sequence of finite acyclic based complexes. Suppose that in each degree the basis of $C_i$ is the concatenation of the image of the basis of $C'_i$ and lifts of the basis of $C''_i$. Then
\[
\tau(C_*)=\pm\tau(C'_*)\tau(C''_*).
\]
The sign accounts for permutations of vectors in the basis comparisons. See \cite{M66,R01}, allowing for reciprocal conventions.

\paragraph{Homological computation.}
Let $E_*$ be a finite based free complex over $\Lambda=\Z[t,t^{-1}]$ and suppose that $K\otimes_\Lambda E_*$ is acyclic, where $K=\Q(t)$. Write $\doteq$ for equality up to a unit $\pm t^k$ of $\Lambda$ in this section. Then
\[
\tau(K\otimes_\Lambda E_*)\doteq
\prod_i\bigl(\operatorname{ord}_{\Lambda}H_i(E_*)\bigr)^{(-1)^{i+1}}.
\] 
See \cite[Theorem 3.5 and Section 4.1]{M11}.

\subsection{Twisted Reidemeister torsion of a manifold pair}\label{sec:twisted-torsion}
Let $Z$ be a connected manifold with a finite CW structure and let $A\subseteq Z$ be a subcomplex. We use $(Z,A)=(M,\varnothing),(N,\varnothing),(W,N),(W,M)$, and $(W,\varnothing)$. A chosen class $\phi\in H^1(Z;\Z)$, viewed as a homomorphism on $\pi=\pi_1(Z)$, defines the representation
\[
\rho_\phi:\pi_1(Z)\longrightarrow K^\times,\qquad
\rho_\phi(\gamma)=t^{\phi(\gamma)}.
\]
Let $\widehat Z$ be the universal cover and $\widehat A$ the full preimage of $A$. The group \(\pi\) acts on the cellular chains of \(\widehat Z\) from the left by deck transformations and on \(K\) from the right by
$a\cdot\gamma=a\,t^{\phi(\gamma)}$. The twisted cellular chain complex is
\[
C_*^\phi(Z,A;K)=K\otimes_{\Z[\pi_1(Z)]}
 C_*^{\mathrm{cell}}(\widehat Z,\widehat A;\Z).
\]
This is the one-dimensional twisted cellular construction of \cite[Sections 2.1--2.2]{F13}, with the module actions specified above.

An ordering, orientation, and choice of one lift of each cell of $Z\setminus A$ give bases of the twisted chain groups. If the resulting based chain complex \(C_*^\phi(Z,A;K)\) is acyclic, we define its \emph{twisted Reidemeister torsion} by
\[
\tau(Z,A;\phi):=\tau\bigl(C_*^\phi(Z,A;K)\bigr).
\]
This torsion is well defined up to multiplication by \(\pm t^k\), where \(k\in\mathbb Z\).  Write $\tau(Z,\phi)$ when $A=\varnothing$, and abbreviate this to $\tau(Z)$ when the coefficient system has been fixed. Reordering cells or reversing orientations contributes at most a sign. Replacing a lift by its translate under $\gamma$ multiplies its basis vector by $t^{\phi(\gamma)}$. These choices therefore change the torsion by a factor $\pm t^k$.

Assume that $\phi$ is primitive and put $H=\ker\phi$. The infinite cyclic cover is the quotient $Z_\phi=\widehat Z/H$. Write $q:\widehat Z\to Z_\phi$ for the quotient map and $A_\phi=q(\widehat A)$ for the full preimage of $A$ in $Z_\phi$. The deck group $\pi/H$ is identified with $\Z$ by $\phi$. Thus $q(\gamma x)=t^{\phi(\gamma)}q(x)$ for $\gamma\in\pi$. The integral cellular chains of the cyclic cover are modules over the group ring $\Lambda=\Z[t,t^{-1}]$ through this deck action.

Give $\Lambda$ the right $\Z[\pi]$-action $\lambda\cdot\gamma=\lambda t^{\phi(\gamma)}$. The quotient map induces an isomorphism of chain complexes over $\Lambda$
\[
\Lambda\otimes_{\Z[\pi]} C_*^{\mathrm{cell}}(\widehat Z,\widehat A;\Z)
 \xrightarrow{\ \cong\ }
 C_*^{\mathrm{cell}}(Z_\phi,A_\phi;\Z),
 \qquad \lambda\otimes c\longmapsto \lambda q_\#(c).
\]
Indeed, $q_\#(\gamma c)=t^{\phi(\gamma)}q_\#(c)$, so the map respects the tensor relation. If $\widehat e$ is the chosen lift of a cell of $Z\setminus A$, then $1\otimes\widehat e$ corresponds to the chosen cyclic lift $q_\#(\widehat e)$. These vectors form $\Lambda$-bases on both sides, since all lifts of the cell in $Z_\phi$ are translates of the chosen lift by powers of $t$. The map commutes with the cellular differentials because $q$ is cellular.

The chains in this isomorphism have integral coefficients. To compute torsion, we extend scalars from $\Lambda$ to its fraction field $K$. Associativity of tensor products gives the based isomorphism
\[
 K\otimes_\Lambda C_*^{\mathrm{cell}}(Z_\phi,A_\phi;\Z)
 \cong K\otimes_{\Z[\pi]} C_*^{\mathrm{cell}}(\widehat Z,\widehat A;\Z)
 = C_*^\phi(Z,A;K).
\]
Both descriptions therefore give the same torsion when the resulting $K$-complex is acyclic. 

\subsection{Torsion of a closed surface bundle}\label{sec:bundle-torsion}
\begin{lemma}\label{lem:bundle-torsion}
Let $Y$ be the mapping torus of an orientation-preserving diffeomorphism $h:F\to F$ of a closed connected oriented surface, and let $\phi$ be its primitive fiber class. Then $C_*^\phi(Y;K)$ is acyclic and

\begin{equation}\label{bundle-torsion}
\tau(Y,\phi)\doteq
 \prod_{i=0}^{2}\det\!\left(tI-h_*^{-1}\mid_{ H_i(F;\Q)}\right)^{(-1)^{i+1}}
 =\frac{\Delta_Y(t)}{(t-1)^2}.
\end{equation}
\end{lemma}

\begin{proof}
The infinite cyclic cover $Y_\phi$ is the pullback of the bundle along $\mathbb R\to S^1$, so $Y_\phi\cong F\times\mathbb R$. With the deck generator of Section~\ref{sec:fibers}, $t$ acts on $V_i=H_i(F;\Z)$ by $h_*^{-1}$. The presentation argument of Section~\ref{sec:alexander} applies in every degree and gives
\[
H_i(Y_\phi;\Z)\cong
\coker\!\left(tI-h_*^{-1}:\Lambda\otimes_{\Z}V_i\longrightarrow
\Lambda\otimes_{\Z}V_i\right).
\]
The presentation matrices have monic, nonzero determinants. Localizing to $K$ makes them invertible, so the localized homology vanishes. The homological computation of torsion gives the product in \eqref{bundle-torsion}.

Since \(F\) is connected and \(h\) preserves orientation, the induced maps \(h_*:H_i(F;\mathbb Q)\to H_i(F;\mathbb Q)\) are the identity for \(i=0,2\). Each contributes $(t-1)^{-1}$. Degree one contributes $\det(tI-h_*^{-1}\mid_{ H_1(F;\Q)})=\Delta_Y(t)$ by Section~\ref{sec:alexander}. Reversing the deck convention substitutes $t^{-1}$ for $t$, which changes the result only by a Laurent unit by reciprocity.
\end{proof}

For the class $m\phi$, $m\ge1$, the coefficient system sends $\gamma$ to $(t^m)^{\phi(\gamma)}$. Substituting $t^m$ for $t$ in the twisted cellular matrices preserves acyclicity over $K$ and gives
\[
\tau(Y,m\phi)\doteq\frac{\Delta_Y(t^m)}{(t^m-1)^2}.
\]

\subsection{Relative handle complexes}\label{Relative-complex}
Let $W:N\to M$ be a ribbon rational homology cobordism and let $X\to W$ be the infinite cyclic cover associated to a primitive class $\phi\in H^1(W;\Z)$. Write $N'$ and $M'$ for the full preimages of $N$ and $M$. A ribbon handle decomposition relative to $N$ has only handles of indices one and two. Since $\chi(W,N)=0$, their numbers agree. Choose one lift $\widetilde e$ of each relative handle. Its translates $\{t^k\widetilde e:k\in\Z\}$ form a $\Z$-basis of the summand $\Lambda\widetilde e$, a free copy of $\Lambda$ in the corresponding relative chain group. Writing $r$ for the number of handles of each index, the relative handle complex in degrees two and one is

\begin{equation}\label{complex}
C_*(X,N';\Z)=\bigl[\Lambda^r\xrightarrow{A(t)}\Lambda^r\bigr].
\end{equation}
The coefficient of $t^k$ in the $ij$-entry records the signed incidence of the attaching sphere of the chosen lift of the $j$th two-handle with the belt sphere of the $t^k$-translate of the chosen lift of the $i$th one-handle.

Put $D(t)=\det A(t)$. Specializing at $t=1$ gives the ordinary integral relative handle matrix. It is invertible over $\Q$ in the rational case and over $\Z$ in the integral case, so
\[
D(1)\ne0\quad\text{in the rational case},\qquad
D(1)=\pm1\quad\text{in the integral case}.
\]
In particular, the twisted relative complex \(C_*^\phi(W,N;K)\) is acyclic over $K$.

Turning the handle decomposition upside down gives the dual handle complex relative to $M'$ in degrees three and two. In compatible lifted dual bases its matrix is $A(t^{-1})^T$, up to orientation signs. The deck generator remains fixed. For lifted attaching and belt data $a$ and $b$, deck invariance of oriented intersection numbers gives
\[
a\cdot(t^k b)=(t^{-k}a)\cdot b.
\]
In the dual complex the handles exchange roles. Exchanging them transposes the matrix, and the displayed identity changes the recorded exponent from $k$ to $-k$. This is the involution $t\mapsto t^{-1}$ on $\Lambda$. The outgoing twisted relative complex \(C_*^\phi(W,M;K)\) is therefore acyclic over $K$. Applying the two-degree torsion calculation gives
\[
\tau(W,N;\phi)\doteq D(t),\qquad
\tau(W,M;\phi)\doteq D(t^{-1})^{-1}.
\]

\subsection{Comparing the two boundaries}\label{sec:boundaries}
The following factorization is a consequence of Reidemeister torsion duality and the ribbon handle decomposition \cite[Lemma 2.5]{CF13} and \cite[Corollary 2.5]{S26}.
\begin{lemma}\label{lem:boundary-factor}
Let \(W:N\to M\) be a ribbon rational homology cobordism between closed oriented \(3\)-manifolds. Suppose that $\phi\in H^1(W;\mathbb{Z})$ restricts to primitive fibered classes $\phi_N$ and $\phi_M$ on the two boundaries. For the corresponding monodromy polynomials,
\begin{equation}\label{factor}
\Delta_M(t)\doteq\Delta_N(t)D(t)D(t^{-1}).
\end{equation}
\end{lemma}

\begin{proof}
For $Y=N$ or $M$, use the coefficient system of $\phi$ on $W$ and its restriction $\phi_Y$ on $Y$. The based twisted cellular complexes fit into a short exact sequence
\[
0\longrightarrow C_*^{\phi_Y}(Y;K)\longrightarrow C_*^\phi(W;K)
\longrightarrow C_*^\phi(W,Y;K)\longrightarrow0.
\]
The boundary and relative complexes are acyclic, so the long exact sequence gives acyclicity of the middle complex. Using compatible cellular bases, multiplicativity of the Reidemeister torsion and the relative handle calculations give
\[
\tau(W,\phi)\doteq\tau(N,\phi_N)D(t)
             \doteq\tau(M,\phi_M)D(t^{-1})^{-1}.
\]
Equation \eqref{bundle-torsion} and rearrangement give
\[
\frac{\Delta_M(t)}{(t-1)^2}
\doteq\frac{\Delta_N(t)}{(t-1)^2}D(t)D(t^{-1}).
\]
The two primitive classes give the same denominator. Cancelling it proves \eqref{factor}.
\end{proof}

\section{Integral minimality}\label{sec:integral}
\subsection{Stallings'  homology theorem}\label{homology-groups}
We first recall the group-theoretic results needed in the proof of Theorem~\ref{criterion}. Let  $G$ be a discrete group. Choose a classifying space $BG=K(G,1)$,
a connected CW complex with $\pi_1(BG)=G$ and $\pi_i(BG)=0$ for
$i\geq2$. The homology of $G$ with coefficients in a commutative ring
$R$ (with trivial $G$-action) is
\[
 H_i(G;R):=H_i(BG;R).
\]
This is independent of the chosen model for $BG$.  
In particular,
\[
 H_1(G;\mathbb Z)\cong G_{\mathrm{ab}}=G/[G,G],
 \qquad H_1(G;\mathbb Q)\cong G_{\mathrm{ab}}\otimes\mathbb Q.
\]

If $Y$ is a connected CW complex with $\pi_1(Y)=G$, its classifying
map $c:Y\to BG$ induces an isomorphism
\[
 H_1(Y;R)\xrightarrow{\cong}H_1(G;R)
\]
for $R=\mathbb Z$ or $\mathbb Q$. In degree two, there is a
surjection but not necessarily an isomorphism. By Hopf's theorem,
there is an exact sequence
\[
 \pi_2(Y)\xrightarrow{\,h\,}H_2(Y;\mathbb Z)
 \xrightarrow{\,c_*\,}H_2(G;\mathbb Z)\longrightarrow0,
\]
where $h$ is the Hurewicz map. Equivalently, the kernel of $c_*$
is the subgroup generated by spherical homology classes.
Tensoring with the flat $\mathbb Z$-module $\mathbb Q$ gives
\[
 \pi_2(Y)\otimes\mathbb Q\longrightarrow H_2(Y;\mathbb Q)
 \twoheadrightarrow H_2(G;\mathbb Q)\longrightarrow0.
\]

For a group $G$, define its \emph{ordinary lower central series} by
\[
 \gamma_1(G)=G,\qquad
 \gamma_{n+1}(G)=[G,\gamma_n(G)].
\]
Thus $\gamma_2(G)=[G,G]$ and $G/\gamma_n(G)$ is nilpotent
of class at most $n-1$. For a normal subgroup $H\triangleleft G$,
its \emph{isolator} is
\[
 \sqrt[G]{H}:=\{g\in G:\text{some }m\geq1
                         \text{ satisfies }g^m\in H\}.
\]
For a general normal subgroup this set need not be a subgroup.
For $H=\gamma_n(G)$ it is a \emph{characteristic subgroup}:
$G/\gamma_n(G)$ is nilpotent, and the torsion elements of a
nilpotent group form a subgroup. The isolator is the inverse image
of that torsion subgroup. 

The \emph{rational lower central series} is
\[
 \gamma_n^{\mathbb Q}(G):=\sqrt[G]{\gamma_n(G)}
 =\{g\in G:\exists m\geq1,\ g^m\in\gamma_n(G)\}.
\]
The quotient $G/\gamma_n^{\mathbb Q}(G)$ is the maximal
torsion-free quotient of the nilpotent group $G/\gamma_n(G)$.
These subgroups are functorial: a homomorphism $u:G\to H$ satisfies
$u(\gamma_n^{\mathbb Q}(G))\subseteq\gamma_n^{\mathbb Q}(H)$.
A group \(G\) is residually nilpotent if its lower central series satisfies
\[
\bigcap_{n\geq1}\gamma_n(G)=\{1\}.
\]
The lower central series extends to transfinite ordinals by setting
\[
\gamma_{\alpha+1}(G)=[G,\gamma_\alpha(G)],
\qquad
\gamma_\lambda(G)=\bigcap_{1\leq\alpha<\lambda}\gamma_\alpha(G)
\]
for each limit ordinal \(\lambda\). The group is transfinitely nilpotent if \(\gamma_\alpha(G)=\{1\}\) for some ordinal \(\alpha\). In particular, every residually nilpotent group is transfinitely nilpotent.
Finally, \(G\) is residually torsion-free nilpotent if
\[
\bigcap_{n\geq1}\gamma_n^{\mathbb Q}(G)=\{1\}.
\]
Residual torsion-free nilpotence implies residual nilpotence.

We use both the integral and rational versions of Stallings'
theorem. 

\begin{theorem}[{\cite[Theorem~3.4]{S65}}]\label{Stallings-integral}
Let $f:G\to H$ be a group homomorphism inducing an isomorphism
on $H_1(-;\mathbb Z)$ and a surjection on $H_2(-;\mathbb Z)$.
Then, for every $n\geq 1$, the induced map
\[
G/\gamma_n(G)\longrightarrow H/\gamma_n(H)
\]
is an isomorphism.
\end{theorem}

\begin{theorem}[{\cite[Theorem~7.3]{S65}}]\label{Stallings-rational}
Let $f:G\to H$ be a group homomorphism inducing an isomorphism
on $H_1(-;\mathbb Q)$ and a surjection on $H_2(-;\mathbb Q)$.
Then, for every $n\geq 1$, the induced map
\[
G/\gamma_n^{\mathbb Q}(G)
\longrightarrow H/\gamma_n^{\mathbb Q}(H)
\]
is injective.
\end{theorem}

The integral version is used in the proof of
Theorem~\ref{criterion}. The rational version is used in the
proof of Theorem \ref{prop:main}.

\subsection{A monodromy criterion for minimality}\label{sec:monodromy-criterion}
\begin{proof}[Proof of Theorem \ref{criterion}]
\enlargethispage{2\baselineskip}
Let $W:N\to M$ be such a cobordism. The primitive fibered class \(\phi_M\in H^1(M;\mathbb Z)\) extends uniquely to a primitive class \(\phi\in H^1(W;\mathbb Z)\), whose restriction \(\phi_N\in H^1(N;\mathbb Z)\) is also primitive. By Sun’s theorem \cite[Theorem~1.1]{S26}, \(\phi_N\) is fibered. Apply \eqref{factor}. Any irreducible nonunit factor of $D$ must divide $\Delta_M$. Reciprocity forces that factor also to divide $D(t^{-1})$, giving multiplicity at least two in $\Delta_M$. Hence $D=ct^k$ over $\Q[t,t^{-1}]$. Since $D$ is integral and $D(1)=\pm1$, we have $D=\pm t^k$.

Recall from Section~\ref{Relative-complex} that \(A(t)\) is the matrix in \eqref{complex}. Since  $D(t)= \det A(t)=\pm t^k$ is a unit of $\Lambda$, we apply the adjugate formula
\[
A(t)\operatorname{adj}(A(t))=\operatorname{adj}(A(t))A(t)=\det(A(t))I.
\]
It gives an inverse with entries in $\Lambda$:
\[A(t)^{-1}=(\det A(t))^{-1}\operatorname{adj}(A(t)).\]
Let \(p:X=W_\phi\to W\) be the associated infinite cyclic cover. Since both restrictions of \(\phi\) are primitive, \(N'\) and \(M'\) are connected. The relative handle complex for $(X,N')$ is concentrated in degrees two and one, with differential $A(t)$. Its only possible homology groups are therefore $\ker A(t)$ and $\coker A(t)$, both zero. From the outgoing boundary, the relative complex for $(X,M')$ has differential $A(t^{-1})^T$ in degrees three and two. Its determinant is $\pm t^{-k}$, also a unit, so this complex is acyclic as well. Thus
\[
H_*(X,M';\Z)=H_*(X,N';\Z)=0.
\]
These are ordinary integral relative homology groups: the $\Lambda$-module notation records the deck action on the lifted chains. The long exact sequences of the pairs show that both boundary inclusions induce integral homology isomorphisms. Equation \eqref{factor} also gives $\Delta_N\doteq\Delta_M$, so both fibers have the same positive genus.

Let $(i_M)_*:\pi_1(M)\twoheadrightarrow\pi_1(W)$ be induced by the outgoing inclusion. It is surjective because the reversed handle decomposition has only two- and three-handles. With $\phi_M=\phi\circ (i_M)_*$, covering-space theory identifies
\[
G=\pi_1(M')=\ker\phi_M,\qquad H=\pi_1(X)=\ker\phi.
\]
Here and below the cover groups are identified with their images under the injective covering homomorphisms. The restriction $f=(i_M)_*|_G:G\to H$ is well-defined. For every $w\in H$, surjectivity of $(i_M)_*$ gives $u\in\pi_1(M)$ satisfying $(i_M)_*(u)=w$, and
\[
\phi_M(u)=\phi((i_M)_*(u))=\phi(w)=0.
\]
Hence $u\in G$ and $f(u)=w$, proving $f:G\twoheadrightarrow H$.

The classifying maps of \(M'\) and \(X\) induce isomorphisms on \(H_1\) and surjections on \(H_2\). By naturality, we obtain the commutative diagram
\[
\begin{array}{ccc}
H_2(M';\mathbb Z)&\xrightarrow{\cong}&H_2(X;\mathbb Z)\\
\downarrow&&\downarrow\\
H_2(G;\mathbb Z)&\xrightarrow{f_*}&H_2(H;\mathbb Z).
\end{array}
\]
Since the vertical maps are surjective, so is \(f_*\). Similarly, in degree one, all three other maps are isomorphisms, so \(f_*\) is an isomorphism on \(H_1\).

By Stallings’ integral theorem,
\[
\overline f_n:G/\gamma_n(G)\xrightarrow{\cong}H/\gamma_n(H)
\qquad(n\geq1).
\]

Since \(G\) is a closed orientable surface group, it is residually torsion-free nilpotent (see \cite[Corollary~2]{B10}) and hence residually nilpotent. Hence
\[
\bigcap_{n\geq1}\gamma_n(G)=\{1\}.
\] 
For $g\in\ker f$, the induced isomorphisms from  Theorem \ref{Stallings-integral} satisfy
\[
\overline f_n(g\gamma_n(G))=\gamma_n(H).
\]
Their injectivity implies $g\in\gamma_n(G)$ for every $n$, so residual nilpotence gives $g=1$. Thus $f$ is injective and, being already surjective, is an isomorphism.
The maps fit into compatible exact sequences
\[
\begin{array}{ccccccccc}
1&\longrightarrow&G&\longrightarrow&\pi_1(M)&\xrightarrow{\phi_M}&\Z&\longrightarrow&1\\
&&\downarrow f&&\downarrow (i_M)_*&&\downarrow\mathrm{id}\\
1&\longrightarrow&H&\longrightarrow&\pi_1(W)&\xrightarrow{\phi}&\Z&\longrightarrow&1.
\end{array}
\]
Since \(f\) and \(\mathrm{id}\) are isomorphisms, the short five lemma implies that
$(i_M)_*:\pi_1(M)\xrightarrow{\cong}\pi_1(W).$

Let $i_M:M\hookrightarrow W$ and $i_N:N\hookrightarrow W$ be the boundary inclusions. We have proved that $(i_M)_*$ is an isomorphism. Since the closed fiber $F_M$ has positive genus, its universal cover $\widehat F_M$ is $\mathbb R^2$. Consequently,
\[
\widehat M\cong\widehat F_M\times\mathbb R\cong\mathbb R^3,
\qquad \pi_k(M)=0\quad(k\geq2).
\]
Thus $M$ is aspherical. For any connected CW complex $Z$, based maps to $M$ satisfy
\[
[Z,M]_*\cong\operatorname{Hom}(\pi_1(Z),\pi_1(M)),
\]
where the left side denotes based homotopy classes. Taking $Z=W$, the inverse of $(i_M)_*$ is therefore realized by a map $r:W\to M$ with $r_*=(i_M)_*^{-1}$. Since $(r\circ i_M)_*=\mathrm{id}$, the same classification implies $r\circ i_M\simeq\mathrm{id}_M$. This is equality up to homotopy. Set $u=r\circ i_N:N\to M$.

The relative fundamental class $[W,\partial W]\in H_4(W,\partial W;\Z)$ satisfies
\[
\partial[W,\partial W]=([M],-[N])\in H_3(\partial W;\Z),
\]
because $\partial W=M\sqcup(-N)$. Exactness of
\[
H_4(W,\partial W;\Z)\xrightarrow{\partial}H_3(\partial W;\Z)
\longrightarrow H_3(W;\Z)
\]
therefore gives $(i_M)_*[M]=(i_N)_*[N]$. Applying $r_*$ and using $r\circ i_M\simeq\mathrm{id}_M$ yields
\[
[M]=(r\circ i_M)_*[M]=(r\circ i_N)_*[N]=u_*[N].
\]
By the defining equation $u_*[N]=\deg(u)[M]$, it follows that $\deg(u)=1$.

To prove surjectivity on fundamental groups, put $L=\im(u_*:\pi_1(N)\to\pi_1(M))$ and let $p:M^L\to M$ be the connected cover corresponding to $L$. The covering-space lifting criterion gives $u^L:N\to M^L$ with $p\circ u^L=u$. If this cover has infinitely many sheets, then $M^L$ is noncompact. A connected noncompact oriented three-manifold has zero ordinary top homology, so
\[
H_3(M^L;\Z)=0\quad\Longrightarrow\quad
u_*[N]=p_*(u^L)_*[N]=0,
\]
contrary to $u_*[N]=[M]$. The cover thus has finite degree $d$. With its orientation pulled back from $M$, degree multiplicativity gives
\[
1=\deg(u)=\deg(p)\deg(u^L)=d\deg(u^L).
\]
Since $d\geq1$ and $\deg(u^L)$ is an integer, $d=1$. Hence $[\pi_1(M):L]=1$ and $u_*$ is surjective.

The incoming inclusion $(i_N)_*:\pi_1(N)\to\pi_1(W)$ is injective by the ribbon rational homology cobordism injection theorem \cite[Proposition 2.1]{DLVVW22}. As $r_*$ is an isomorphism, the composition $u_*=r_*\circ(i_N)_*$ is also injective. Therefore
\[
u_*:\pi_1(N)\xrightarrow{\cong}\pi_1(M).
\]
Both $N$ and $M$ are positive-genus surface bundles and hence aspherical. Thus $\pi_k(N)=\pi_k(M)=0$ for every $k\geq2$, so $u$ induces isomorphisms on all homotopy groups as well as on components. Whitehead's theorem makes $u$ a homotopy equivalence.
Both manifolds are Haken, as explained below. Waldhausen rigidity \cite{W68} then gives a homeomorphism $v:N\to M$ homotopic to $u$. Homotopy invariance of degree gives $\deg(v)=\deg(u)=1$, so $v$ preserves orientation. Compatibility and uniqueness of smooth structures in dimension three yield an orientation-preserving diffeomorphism between $N$ and $M$.
\end{proof}
\begin{remark}
A closed orientable three-manifold is Haken if it is irreducible and contains a two-sided incompressible surface of positive genus. Since \(F_M\) is a fiber of \(M\to S^1\), it has a neighborhood homeomorphic to \(F_M\times(-\varepsilon,\varepsilon)\) and is therefore two-sided. The homotopy exact sequence of the bundle contains
\[
\pi_2(S^1)\longrightarrow\pi_1(F_M)
\longrightarrow\pi_1(M).
\]
Since \(\pi_2(S^1)=0\), the inclusion \(F_M\hookrightarrow M\) induces an injection on fundamental groups. Hence \(F_M\) is incompressible. Let \(S\subset M\) be an embedded \(2\)-sphere. Since \(S\) is simply connected, it lifts to an embedded sphere \(\widehat S\) in the universal cover \(\widehat M\cong\mathbb R^3\). By the smooth Schoenflies theorem, \(\widehat S\) bounds a compact \(3\)-ball \(B\).
For any nonidentity deck transformation \(g\), the spheres \(\widehat S\) and \(g(\widehat S)\) are disjoint. Consequently, the balls \(B\) and \(g(B)\) are either disjoint or one is strictly contained in the other. The latter is impossible because \(g\) preserves the lifted Riemannian metric, so the two balls have equal finite volume.
Thus \(B\cap g(B)=\varnothing\) for every nonidentity deck transformation \(g\). The covering projection therefore restricts to an embedding of \(B\) into \(M\), whose boundary is \(S\). Hence every embedded \(2\)-sphere in \(M\) bounds a \(3\)-ball, and \(M\) is irreducible.
\end{remark}
\begin{proof}[Proof of Corollary \ref{integral}]
Apply Theorem \ref{criterion} and Lemmas \ref{cap} and \ref{lem:torus-alexander}.
\end{proof}

\section{The rational case and the primitivity obstruction}\label{sec:rational}
Let $W:N\to M$ be a ribbon rational homology cobordism, where $M$ is a positive-genus surface bundle and $H_1(M;\Z)\cong\Z$. We retain $\Lambda=\Z[t,t^{-1}]$, $R=\Q[t,t^{-1}]$, and $K=\Q(t)$. To apply the integral minimality result of Section~\ref{sec:integral}, we must determine whether \(W\) is an integral homology cobordism. We must also determine whether the unique extension of the primitive fibered class of \(M\) over \(W\) restricts to a primitive class on \(N\). The following lemma shows that both conditions are equivalent and are controlled by the index of the image of \(H_1(N;\mathbb Z)\) in \(H_1(W;\mathbb Z)\).

\begin{lemma}\label{index}
Let \(W:N\to M\) be a ribbon rational homology cobordism between connected closed oriented \(3\)-manifolds, with \(H_1(M;\mathbb Z)\cong\mathbb Z\). The  inclusion \(i_M:M\hookrightarrow W\) induces $H_1(M;\Z)\xrightarrow{\cong}H_1(W;\Z)\cong\Z$. There is an integer $m\geq1$ such that, after choosing generators, the inclusion \(i_N:N\hookrightarrow W\) induces multiplication by \(m\) on \(H_1\):
\[
H_1(N;\Z)\cong\Z\xrightarrow{\ \times m\ } H_1(W;\Z)\cong\Z.
\]
Moreover,
\[
H_k(W,N;\Z)=\begin{cases}\Z/m\Z&k=1,\\0&k\ne1,\end{cases}
\qquad |\det A(1)|=m.
\]
Thus $m=1$ if and only if $W$ is an integral homology cobordism.
\end{lemma}
\begin{proof}
Since $W$ has only two- and three-handles relative to $M$, the inclusion \(i_M:M\hookrightarrow W\) induces a surjection
$\pi_1(M)\twoheadrightarrow\pi_1(W)$. Abelianization gives a surjection $(i_M)_*:\Z\twoheadrightarrow H_1(W;\Z)$. Since \(W\) is a rational homology cobordism, \(H_1(W;\mathbb Z)\) has rank one. A quotient of \(\mathbb Z\) is either \(\mathbb Z\) or a finite cyclic group, so the rank-one condition forces \(H_1(W;\mathbb Z)\cong\mathbb Z\) and \((i_M)_*\) to be an isomorphism.
The relative handle complex with integral coefficients is
\[
0\longrightarrow \Z^r\xrightarrow{B}\Z^r\longrightarrow0,
\qquad B=A(1),
\]
in degrees two and one. Since $B\otimes\Q$ is invertible, $\ker B=0$. Since \(B\) is injective, it follows that
\[
H_2(W,N;\mathbb Z)=0,
\qquad
H_1(W,N;\mathbb Z)\cong\operatorname{coker}B.
\]
The long exact sequence of the pair \((W,N)\) contains
\[
H_2(W,N;\mathbb Z)\longrightarrow H_1(N;\mathbb Z)
\xrightarrow{(i_N)_*}H_1(W;\mathbb Z)
\longrightarrow H_1(W,N;\mathbb Z)
\longrightarrow H_0(N;\mathbb Z)
\longrightarrow H_0(W;\mathbb Z).
\]
The map \(H_0(N;\mathbb Z)\to H_0(W;\mathbb Z)\) is an isomorphism. Using \(H_1(W;\mathbb Z)\cong\mathbb Z\) and the identifications above, exactness gives
\[
0\longrightarrow H_1(N;\mathbb Z)
\xrightarrow{(i_N)_*}\mathbb Z
\longrightarrow \operatorname{coker}B
\longrightarrow 0.
\]
In particular, \((i_N)_*\) is injective, and its image is the kernel of the map \(\mathbb Z\to\operatorname{coker}B\).  The image of $H_1(N;\Z)$ is nonzero by rational homology equivalence, hence is $m\Z$ for a unique $m\geq1$. In particular $H_1(N;\Z)$ is torsion-free, and $\coker B\cong\Z/m\Z$. Smith normal form gives $|\det B|=|\coker B|=m$. The other relative homology groups vanish by the displayed handle complex. If $m=1$, both $B$ and the dual matrix $B^T$ are invertible over $\Z$, proving acyclicity relative to both boundaries. Conversely, integral acyclicity forces $m=1$.
\end{proof}

Let \(\phi\in H^1(W;\mathbb Z)\) be the unique extension of the primitive fibered class \(\phi_M\) on \(M\). By Lemma~\ref{index}, we have
\[
i_M^*\phi=\phi_M,\qquad i_N^*\phi=\phi_N=m\psi_N,
\]
where \(\psi_N\) is a primitive generator of \(H^1(N;\mathbb Z)\). By Sun's theorem \cite{S26}, \(\psi_N\) is fibered. Throughout this section, \(\Delta_N\) denotes the monodromy polynomial associated to \(\psi_N\). Write $X\to W$ for the connected cyclic cover defined by $\phi$, and let $N'$ be the full preimage of $N$. By Lemma~\ref{lem:incoming-cyclic-cover}, $N'$ has $m$ components permuted cyclically by $t$.

\begin{lemma}\label{divisor}
Put $S_m(t)=1+t+\cdots+t^{m-1}$ and $D(t)=\det A(t)$. Then $S_m(t)$ divides $D(t)$ in $R$.
\end{lemma}
\begin{proof}
Choose a component of $N'$. Its class generates $H_0(N';\Q)$ over $R$, and the first $m$ translates form a $\Q$-basis. Since $t^m$ fixes the component, this gives $H_0(N';\Q)\cong R/(t^m-1)$. The cover $X$ is connected, so $H_0(X;\Q)\cong R/(t-1)$. Inclusion sends the class of every component of $N'$ to the same generator of $H_0(X;\Q)$ and thus induces the augmentation
\[
\epsilon:R/(t^m-1)\longrightarrow R/(t-1),\qquad [f(t)]\longmapsto[f(1)].
\]
There is a short exact sequence of $R$-modules
\[
0\longrightarrow R/(S_m)\xrightarrow{\ \iota\ }R/(t^m-1)
\xrightarrow{\epsilon}R/(t-1)\longrightarrow0,
\qquad \iota([f])=[(t-1)f].
\]
Indeed, $t^m-1=(t-1)S_m$, and cancellation in the domain $R$ proves injectivity of $\iota$. Its image is precisely the augmentation kernel.
The long exact sequence of $(X,N')$ contains
\[
H_1(X;\Q)\longrightarrow H_1(X,N';\Q)\xrightarrow{\partial}
H_0(N';\Q)\xrightarrow{\epsilon}H_0(X;\Q)\longrightarrow0.
\]
All maps commute with the deck transformation, so are $R$-linear. Since the relative chain complex is $[R^r\xrightarrow{A(t)}R^r]$, exactness gives
\[
\coker A(t)\twoheadrightarrow\ker\epsilon\cong R/(S_m).
\]
The adjugate identity
\[
A(t)\operatorname{adj}(A(t))=D(t)I
\]
implies $D(t)[v]=0$ for every $[v]\in\coker A(t)$. Hence $D(t)$ annihilates $R/(S_m)$. Applying this to $[1]$ gives $D(t)\in(S_m)$.
\end{proof}

Write $D=S_mE$ with $E\in R$. All the following torsions use the same homomorphism $\phi:\pi_1(W)\to\Z$. On $N$, this system is $m\psi_N$, not $\psi_N$; consequently Section~\ref{sec:torsion} gives
\[
\tau(M,\phi_M)\doteq\frac{\Delta_M(t)}{(t-1)^2},\qquad
\tau(N,m\psi_N)\doteq\frac{\Delta_N(t^m)}{(t^m-1)^2}.
\]
Multiplicativity from the two boundaries gives
\[
\tau(W)\doteq\tau(N,m\psi_N)D(t)
\doteq\tau(M,\phi_M)D(t^{-1})^{-1}.
\]
The cancellation can now be displayed explicitly:
\begin{align*}
\Delta_M(t)
&\doteq\Delta_N(t^m)\frac{(t-1)^2}{(t^m-1)^2}D(t)D(t^{-1})\\
&=\Delta_N(t^m)\frac{S_m(t)S_m(t^{-1})}{S_m(t)^2}E(t)E(t^{-1})\\
&=t^{1-m}\Delta_N(t^m)E(t)E(t^{-1}).
\end{align*}
Here $S_m(t^{-1})=t^{1-m}S_m(t)$. Since the monomial $t^{1-m}$ is a unit, we obtain
\begin{equation}\label{rational-factor}
\boxed{\Delta_M(t)\doteq\Delta_N(t^m)E(t)E(t^{-1}).}
\end{equation}
In this formula $\doteq$ permits multiplication by $ct^k$, where $c\in\Q^\times$ and $k\in\Z$.

\begin{proof}[Proof of Theorem \ref{main}]
For $M=S^3_0(T_{p,q})$, every irreducible factor of $\Delta_M$ is reciprocal and has multiplicity one. If an irreducible nonunit $f$ divides $E$, then \eqref{rational-factor} implies $f\mid\Delta_M$. Reciprocity implies $f\mid E(t^{-1})$ as well. Thus $f^2\mid\Delta_M$, a contradiction. Hence $E$ is a unit of $R$, and
\[
\Delta_M(t)=ct^k\Delta_N(t^m)
\]
for some $c\ne0$ and $k\in\Z$.
For a nonzero Laurent polynomial $f$, put
\[
\operatorname{supp}(f)=\{j\in\Z:\text{the coefficient of }t^j\text{ in }f\text{ is nonzero}\}.
\]
The displayed equality implies $\operatorname{supp}(\Delta_M)\subset k+m\Z$. But the normalization \eqref{initial} gives $0,1\in\operatorname{supp}(\Delta_M)$. Therefore $m\mid(1-0)$, so $m=1$. Lemma \ref{index} now gives integral acyclicity, and Corollary \ref{integral} gives an orientation-preserving diffeomorphism $N\cong M$. Mirroring preserves the polynomial up to a unit, so the same proof applies to mirror torus knots.
\end{proof}

\begin{remark}\label{support}
For any positive-genus bundle satisfying the hypotheses of Theorem~\ref{criterion} and \(H_1(M;\mathbb Z)\cong\mathbb Z\), define
\[
d(\Delta_M)=\gcd\{|i-j|:i,j\in\operatorname{supp}(\Delta_M),\ i\ne j\}.
\]
The same proof gives $m\mid d(\Delta_M)$. Thus $d(\Delta_M)=1$ is a sufficient condition for rational minimality. If \(d(\Delta_M)>1\), the divisibility \(m\mid d(\Delta_M)\) does not rule out \(m>1\), so this argument alone cannot exclude a nonprimitive incoming fiber class. It does not, however, show that a cobordism with \(m>1\) exists; Section~\ref{sec:examples} constructs an example of one.
\end{remark}
Before proving Corollary~\ref{Cables of torus knots}, we recall a few standard facts about cable knots. Let \(J\subset S^3\) be a knot, and let \(\mu_J,\lambda_J\) denote its meridian and preferred longitude. For coprime positive integers \(p,q\), the \((p,q)\)-cable \(C_{p,q}(J)\) is the simple closed curve on \(\partial\nu J\) representing
\[
p[\lambda_J]+q[\mu_J]\in H_1(\partial\nu J;\mathbb Z).
\]
With this convention, its winding number, denoted by $w(C_{p,q}(J))$, in \(\nu J\) is \(p\). Equivalently, let \(P_{p,q}\subset S^1\times D^2\) be the curve of slope \(p\lambda+q\mu\) on the boundary of the standard solid torus. Then \(C_{p,q}(J)=P_{p,q}(J)\) is the satellite knot obtained by placing this pattern in \(\nu J\), with the solid-torus longitude and meridian identified with \(\lambda_J\) and \(\mu_J\), respectively. The standard cable formulas are
\[
\Delta_{C_{p,q}(J)}(t)
=\Delta_{T_{p,q}}(t)\Delta_J(t^p),
\qquad
g(C_{p,q}(J))=p\,g(J)+g(T_{p,q}),
\]
and the cable of a fibered knot is fibered by \cite[Theorem~5]{S78}. 

\begin{proof}[Proof of Corollary \ref{Cables of torus knots}] Since \(T_{a,b}\) is fibered, its cable \(K\) is fibered. Thus \(M_K\) is a surface bundle with \(H_1(M_K;\mathbb Z)\cong\mathbb Z\).
The Alexander polynomial of a cable satisfies
\[
\Delta_K(t)=\Delta_{T_{a,b}}(t^p)\Delta_{T_{p,q}}(t).
\]
Since $\Delta_{T_{a,b}}(t)$ has distinct nonzero roots,
so does $\Delta_{T_{a,b}}(t^p)$. Thus both factors are
square-free products of reciprocal cyclotomic polynomials over \(\mathbb Q\). We show that they have no common root.
Suppose \(\zeta\) is a common root. Since
\[
\Delta_{T_{p,q}}(\zeta)=0,
\]
we have \(\zeta^{pq}=1\). Hence the order of \(\zeta^p\) divides \(q\). On the other hand,
\[
\Delta_{T_{a,b}}(\zeta^p)=0
\]
implies that the order of \(\zeta^p\) divides \(ab\) and divides neither \(a\) nor \(b\). This contradicts the assumption that \(\gcd(q,a)=1\) or \(\gcd(q,b)=1\).
Therefore \(\Delta_K\) is square-free, with every irreducible factor reciprocal. Moreover, since \(p>1\), the normalized polynomial satisfies
\[
\begin{aligned}
\Delta_K(t)
&=\bigl(1+O(t^p)\bigr)
  \bigl(1-t+O(t^2)\bigr)\\
&=1-t+O(t^2).
\end{aligned}
\]
Thus the support of \(\Delta_K\) contains both \(0\) and \(1\). By Remark~\ref{support}, \(M_K\) is minimal under ribbon rational homology cobordism.
\end{proof}
\section{Examples, counterexamples and relation to knot minimality}\label{sec:examples}

\subsection{A  counterexample over the rationals}\label{sec:rational-example}
\begin{proof}[Proof of Proposition \ref{cable-example}]
We have \(K=C_{2,1}(J)\) and \(J=T_{2,3}\) is fibered with \(g(J)=1\), and \(T_{2,1}\) is the unknot. Thus 
$g(K)=2$ and 
\[
\Delta_K(t)=\Delta_J(t^2)\Delta_{T_{2,1}}(t)
=t^4-t^2+1=\Phi_{12}(t).
\]
Both the discussion following \cite[Proposition~4.10]{G81}
and \cite[Corollary~5.4]{G81} apply to \(K\).
Thus \(K\) is ribbon-minimal by
\cite[Theorem~1.3]{G81}.

A knot is prime if a decomposition $L=L_1\#L_2$ forces one summand to be the unknot. The standard primeness theorem for cable knots states that a cable of winding number greater than one of a nontrivial companion is prime. It applies here because the winding number is two and $J$ is the trefoil.

We use the surgery construction of Cochran–Franklin–Horn \cite[Proposition~2.1]{CFH10}. For each positive integer \(r\), their result gives a \(\mathbb Z[1/r]\)-homology cobordism \(W\colon M_J\to M_{C_{r,1}(J)}\). Their proof constructs \(W\) from \(M_J\times[0,1]\) by attaching one \(1\)-handle and one \(2\)-handle, so \(W\) is ribbon in this direction. In our case \(r=2\). Since \(\mathbb Q\) is flat over \(\mathbb Z[1/r]\), \(H_*(W,M_J;\mathbb Q)=0\); Poincaré–Lefschetz duality gives \(H_*(W,M_{C_{r,1}(J)};\mathbb Q)=0\) as well.
This proves that \(M_J\le_{\mathbb Q}M_K\).

Now we prove that the two zero surgeries \(M_J\) and \(M_K\) are not diffeomorphic. For a knot \(L\), a generator of \(H^1(M_L;\mathbb Z)\cong\mathbb Z\) determines a surjection
   \[
   \phi_L:\pi_1(M_L)\to\mathbb Z.
   \]
Since the two primitive generators of \(H^1(M_L;\mathbb Z)\) have the same kernel, we denote the associated infinite cyclic cover by \(\widetilde M_L\).
If \(M_J\) and \(M_K\) were diffeomorphic, the diffeomorphism would identify their primitive cohomology classes up to sign. It would therefore carry \(\ker\phi_J\) to \(\ker\phi_K\), and lift to a homeomorphism
   \[
   \widetilde M_J\cong\widetilde M_K.
   \]
   In particular, the first homology groups of these covers would have the same dimension.
Here both knots are fibered. Their infinite cyclic covers are products of their capped-off fibers with \(\mathbb R\), so
   \[
\dim_\Q H_1(\widetilde M_J;\Q)=2g(J)=2,\qquad
\dim_\Q H_1(\widetilde M_K;\Q)=2g(K)=4.
\]
This contradicts the existence of such a diffeomorphism.
Finally, Theorem \ref{criterion} applies to $M_K$, since $\Phi_{12}$ is square-free and reciprocal. This proves its integral minimality.
\end{proof}
The Alexander polynomial of the knot $K$ in Proposition \ref{cable-example}   has support $\{0,2,4\}$, with $d(\Delta_K)=2$. It demonstrates why the support condition in Section~\ref{sec:rational} cannot simply be dropped. 

\subsection{A  counterexample over the integers}\label{sec:integral-example}
In this section, we prove Proposition \ref{integral-example}. Use the twisted Mazur patterns $Q_n$ with the convention of Petkova--Wong \cite{PW23}. Put
\[
J=T_{2,3},\qquad P=Q_1,\qquad B=P(U)=9_{42},\qquad A=P(J),\qquad K=A\#(-B).
\]

By \cite[Theorems 1.0.5--1.0.6]{PW23}, for a nontrivial companion $J$ and $n\ge0$,
\[
g(Q_n(J))=g(J)+n+1,
\]
and that $Q_n(J)$ is fibered precisely when $J$ is fibered and $n\notin\{-1,0\}$. The pattern conventions in \cite{PW23} give $Q_0(U)=U$ and $Q_1(U)=9_{42}$. The latter knot is fibered of genus two. Applying these facts with $n=1$ and the trefoil companion gives
\[
g(B)=2,\qquad g(A)=3,\qquad g(K)=5,
\]
and all three knots are fibered. Define
\[
p(t)=t^4-2t^3+t^2-2t+1,\qquad q(t)=t^2-t+1.
\]
The polynomial of $9_{42}$ \cite{TKA26} and the winding-one satellite formula give
\[
\Delta_B(t)\doteq p(t),\qquad \Delta_A(t)\doteq p(t)q(t),\qquad \Delta_K(t)\doteq p^2(t)q(t).
\]
Both $p$ and $q$ are reciprocal and irreducible over $\Q$. To show that \(p(t)\) is irreducible over \(\mathbb Q\), reduce it modulo \(3\). We obtain
\[
\overline p(t)=t^4+t^3+t^2+t+1=\Phi_5(t).
\]
Let \(\zeta\) be a primitive fifth root of unity in \(\overline{\mathbb F}_3\), the algebraic closure of \(\mathbb F_3\). The Frobenius automorphism \(x\mapsto x^3\) gives the orbit
\[
\zeta\mapsto\zeta^3\mapsto\zeta^4
\mapsto\zeta^2\mapsto\zeta.
\]
Every polynomial \(f\in\mathbb F_3[t]\) vanishing at \(\zeta\) also vanishes  at all four distinct elements of the orbit and has degree at least four if it is nonzero. Since \(\overline p\) has degree four, it is irreducible over \(\mathbb F_3\).
Since \(p\) is monic and its reduction modulo \(3\) is irreducible, Gauss’s lemma implies that \(p\) is irreducible over \(\mathbb Q\).

To prove the minimality of $K$ in Proposition \ref{integral-example}, we first prove that $A$ and $B$ are minimal and prime knots. In fact, we prove that $A$ and $B$ are $\leq_h$ minimal. 
Write $H\le_h L$ when there is a strongly homotopy-ribbon concordance from $H$ to $L$ in a homotopy $S^3\times I$, as in \cite{AR26}. More explicitly, the ambient cobordism is homotopy equivalent to $S^3\times I$. Write \(E_H=S^3\setminus\operatorname{int}\nu(H)\) for the exterior of \(H\). The concordance exterior admits a handle decomposition relative to \(E_H\) containing only \(1\)- and \(2\)-handles. An ordinary ribbon concordance has this property. Consequently minimality for $\le_h$ implies ribbon-minimality.

\begin{lemma}\label{lem:fibered-predecessor}
If \(J\le_h K\) and \(K\) is fibered, then \(J\) is fibered.
\end{lemma}

\begin{proof}
Let \(C\) be a strongly homotopy-ribbon concordance from \(J\) to \(K\)
in a homotopy \(S^3\times I\). Its exterior
\[
W:E_J\longrightarrow E_K
\]
is a ribbon integral homology cobordism. The handle condition follows
from the definition of strongly homotopy-ribbon concordance, and
the homology condition follows from the Mayer--Vietoris sequence
for the decomposition of the ambient cobordism into \(W\) and a
tubular neighborhood of \(C\).
Since \(K\) is fibered, Sun's theorem \cite[Theorem 1.1]{S26} implies that
\(E_J\) is fibered. Hence \(J\) is fibered.
\end{proof}

For a fibered knot \(K\) with fiber \(F\) and monodromy \(h_K\), consider 
\[
\omega(x,y)=x\cdot y,\qquad x,y\in H_1(F;\mathbb Q),
\]
for the algebraic intersection form. Since \(F\) has one boundary component, \(\omega\) is symplectic. A subspace \(L\subset H_1(F;\mathbb Q)\) is called
\emph{isotropic} if \(\omega(x,y)=0\) for all \(x,y\in L\),
and \emph{invariant} under the monodromy if \((h_K)_*(L)=L\).
For surfaces with boundary, we use the analogous definition of a compression body, with the vertical boundary \(\partial F\times[0,1]\) retained.
The following lemma is a version of Gordon’s minimality criterion \cite[Theorem~1.3]{G81} for fibered knots. We give a proof using \cite[Theorem~1.7]{AR26}, which yields the stronger conclusion of \(\leq_h\)-minimality.

\begin{lemma}\label{Compression-Body}
Let \(K\) be a fibered knot with fiber \(F\). If its monodromy has no nonzero invariant isotropic subspace of \(H_1(F;\mathbb Q)\), then \(K\) is \(\le_h\)-minimal.
\end{lemma}
\begin{proof} Suppose \(J\le_h K\). By Lemma \ref{lem:fibered-predecessor}, $J$ is fibered. Let \(F'\) be the fiber of \(J\). By \cite[Theorem 1.7]{AR26}, the monodromy of \(K\) extends over a compression body \(C\), with the monodromies of \(K\) and \(J\) on its boundary surfaces \(F\) and \(F'\). Let \(\Phi:C\to C\) be this extension, let \(i:F\hookrightarrow C\) be inclusion, and set
\[
L_C=\ker\!\left(i_*:H_1(F;\mathbb Q)\longrightarrow H_1(C;\mathbb Q)\right).
\]
The extension satisfies \(i\circ h_K=\Phi\circ i\), so
\[
i_*\circ(h_K)_*=\Phi_*\circ i_*.
\]
Consequently, \((h_K)_*(L_C)\subseteq L_C\). Since \((h_K)_*\) is invertible and \(L_C\) is finite-dimensional, \((h_K)_*(L_C)=L_C\); thus \(L_C\) is invariant.

To see that \(L_C\) is isotropic, describe \(C\) as obtained from \(F'\times I\) by attaching three-dimensional one-handles. The boundaries on \(F\) of their co-core disks are pairwise disjoint curves. Their homology classes span \(L_C\), so all pairwise intersection numbers in \(L_C\) vanish. Hence \(L_C\) is isotropic.

By hypothesis, \(L_C=0\). The dimension formula for a compression body gives
\[
\dim_{\mathbb Q}L_C=g(F)-g(F'),
\]
so \(g(F)=g(F')\), and \(C\) has no one-handles. Thus \(C\) is a product. The monodromies are equivalent, which implies \(J\cong K\). Therefore \(K\) is \(\le_h\)-minimal.
\end{proof}

To check the condition in Lemma \ref{Compression-Body}, we use the following linear algebra criterion.
\begin{lemma}\label{Linear-Algebra-Criteria}
Let \(V\) be a finite-dimensional symplectic vector space over \(\mathbb Q\), and let \(T:V\to V\) be symplectic. Suppose the characteristic polynomial of \(T\) is a product of distinct irreducible polynomials over \(\mathbb Q\), each reciprocal. Then \(V\) has no nonzero \(T\)-invariant isotropic subspace.
\end{lemma}
\begin{proof} Since the minimal polynomial and characteristic polynomial have the same irreducible factors, and \(\chi_T\) is square-free, 
\[
m_T(x)=\chi_T(x)=\prod_f f(x).
\]
Set \(V_{f}=\ker f(T)\). The Primary Decomposition Theorem, applied to this factorization of \(m_T\), gives
\[
V=\bigoplus_f V_{f}
=\bigoplus_f\ker f(T).
\]
Also, for any \(T\)-invariant subspace \(W\) 
\[
W=\bigoplus_f\bigl(W\cap V_f\bigr).
\]
Each \(V_f\) is a simple \(\mathbb Q[t,t^{-1}]\)-module: it is a vector space over the field \(\mathbb Q[t]/(f)\), and its dimension over that field is one because \(f\) occurs only once in the characteristic polynomial.

Let \(\omega\) be the symplectic form on \(V\). 
We claim that \(V_f\) and \(V_g\) are orthogonal whenever \(f\ne g\). By reciprocity, 
\[
f(T^{-1})=T^{-\deg f}f(T).
\]
Since \(f\) and \(g\) are relatively prime, Bézout’s identity implies that \(f(T)\) is invertible on \(V_g=\ker g(T)\). Thus \(f(T^{-1})\) is also invertible on \(V_g\). Since \(T\) preserves \(\omega\), for \(x\in V_f\) and \(y\in V_g\) we have
\[
0=\omega(f(T)x,y)=\omega(x,f(T^{-1})y).
\]
As \(f(T^{-1})\) maps \(V_g\) onto itself, it follows that \(\omega(x,z)=0\) for every \(z\in V_g\). Hence \(\omega(V_f,V_g)=0\) for \(f\ne g\).

Now suppose \(x\in V_f\) lies in \(\operatorname{rad}(\omega|_{V_f})
\),
so \(\omega(x,V_f)=0\). The orthogonality just proved gives \(\omega(x,V_g)=0\) for every \(g\ne f\). Since \(V=\bigoplus_g V_g\), \(x\) is orthogonal to all of \(V\). Nondegeneracy of \(\omega\) on \(V\) implies \(x=0\). Therefore \(\omega|_{V_f}\) is nondegenerate for every \(f\).

Let $W\subset V$ be a \(T\)-invariant subspace. Since each $V_f$ is simple, \(W\cap V_f\) is either \(0\) or \(V_f\). It follows that $W$ is a sum of some of the \(V_f\).
Since each \(V_f\) is nondegenerate for the symplectic form, no nonzero such sum is isotropic. 
\end{proof}
\begin{lemma}
The knot \(A=Q_1(T_{2,3})\) is prime and \(\le_h\)-minimal.
\end{lemma}
\begin{proof}
Since \(\Delta_A(t)\doteq p(t)q(t)\) is a product of distinct reciprocal irreducibles,  \(A\) is \(\le_h\)-minimal by Lemma \ref{Compression-Body} and Lemma \ref{Linear-Algebra-Criteria}.

To prove that \(A\) is prime, we study the JSJ decomposition of its exterior. We first recall the relevant facts about this decomposition. By the JSJ decomposition theorem and geometrization, the exterior of a nontrivial knot in \(S^3\) can be decomposed along disjoint essential tori into Seifert-fibered and hyperbolic pieces. An embedded torus is essential if it is incompressible and not parallel to the boundary. The JSJ decomposition is unique up to isotopy of the cutting tori.

For a composite knot \(K'=K_1\#\cdots\#K_n\), where \(n\geq2\) and each \(K_i\) is a nontrivial prime knot, the JSJ piece meeting \(\partial E_{K'}\) is the composing space
\[
S^1\times\Sigma,
\]
where \(\Sigma\) is a disk with \(n\) open disks removed. In particular, this piece is Seifert-fibered. See \cite[Example~4.2 and Corollary~4.19]{B06}.
A piece whose interior admits a complete finite-volume hyperbolic metric is not Seifert-fibered, and its boundary tori are incompressible. Thus, by uniqueness of the JSJ decomposition, to prove that \(A\) is prime, it suffices to show that the JSJ piece meeting \(\partial E_A\) is hyperbolic.

Let \(V\) be the solid torus containing the pattern \(P=Q_1\) and $E_P=V\setminus\operatorname{int}\nu P$
be the exterior of  $P$.
The exterior of the untwisted Mazur, $Q_0$,  is homeomorphic, up to orientation, to the exterior of the Mazur link \(L7a6\), which is hyperbolic \cite{ABDPR26}.
The patterns \(Q_0\) and \(Q_1\) are related by a homeomorphism of the solid torus \(V\) obtained by twisting once around a meridional disk. This homeomorphism restricts to a homeomorphism
\[
V\setminus\operatorname{int}\nu Q_0
\cong V\setminus\operatorname{int}\nu Q_1.
\]
Hence the hyperbolicity of the exterior of \(Q_0\) implies that the exterior of \(Q_1\) also has hyperbolic interior.

The satellite exterior decomposes as
\[
E_A=E_P\cup_{\partial V}E_J.
\]
The gluing torus \(\partial V\) is incompressible in both pieces, since \(E_P\) has hyperbolic interior and \(J\) is a nontrivial knot. Moreover, it is not parallel to \(\partial E_A\), since \(E_P\) is not a product \(T^2\times[0,1]\).
Since \(E_P\) is hyperbolic and \(E_J\) is Seifert-fibered,
the torus \(\partial V\) is a JSJ torus. The piece meeting \(\partial E_A\) is therefore the hyperbolic piece \(E_P\).
If \(A\) were composite, the JSJ piece meeting \(\partial E_A\) would be a Seifert-fibered composing space. This contradicts uniqueness of the JSJ decomposition.

\end{proof}

\begin{lemma} 
The knot \(B=9_{42}\) is prime and \(\le_h\)-minimal. Its reversed mirror \(-B\) is also prime and \(\le_h\)-minimal.
\end{lemma}
\begin{proof} Since \(\Delta_B(t)\doteq p(t)\) is reciprocal and irreducible,  \(B\) is \(\le_h\)-minimal by Lemma \ref{Compression-Body} and Lemma \ref{Linear-Algebra-Criteria}.

If the fibered knot \(B\) decomposed as a connected sum of two nontrivial knots $L_i$, $i=1,2$, both $L_i$ would be fibered, and
\[
\Delta_{L_1\#L_2}(t)=\Delta_{L_1}(t)\Delta_{L_2}(t),
\qquad
\deg\Delta_{L_i}(t)=2g(L_i)>0.
\]
This contradicts irreducibility of \(p(t)\). Thus \(B\) is prime. Reversing the mirror preserves primeness and carries a strongly homotopy-ribbon concordance to one, so \(-B\) is prime and \(\le_h\)-minimal as well. 
\end{proof}
The following lemma explains the existence of a ribbon homology cobordism that is used in the proof of Proposition \ref{integral-example}.
\begin{lemma}\label{ribbon-satellite}
    Let \(R\subset S^{1}\times D^{2}\) be a pattern of positive winding number \(p\), and suppose \(R(U)\) bounds a smooth ribbon disk in \(B^{4}\). Then, for every knot \(J\), there is a ribbon \(\mathbb Z[1/p]\)-homology cobordism
\[
W\colon M_J\longrightarrow M_{R(J)}.
\]
\end{lemma}
\begin{proof}
    Since \(R(U)\) bounds a disk in \(B^{4}\), it is \(\mathbb Z[1/p]\)-slice. Therefore, there is a \(\mathbb Z[1/p]\)-homology cobordism $W$ between \(M_J\) and \(M_{R(J)}\) by  \cite[Theorem 2.1]{CFHH13}. The construction of $W$ can be summarized as follows.

Write \(\overline R=R(U)\), and choose a meridian \(\alpha\) of the solid torus containing \(R\), so that \(\operatorname{lk}(\alpha,\overline R)=p\). First form a four-manifold \(E\) from \(M_J\times[0,1]\) and \(M_{\overline R}\times[0,1]\) by identifying the solid torus \(\nu(\alpha)\) in the latter with the surgery solid torus at the \(M_J\) end. Make the identification so that a parallel of \(\alpha\) is identified with a meridian of \(J\). The other boundary component produced by this gluing is \(M_{R(J)}\) (see \cite[Proof of Theorem 2.1]{CFHH13} for more details); thus
\[
\partial E=-M_J\sqcup -M_{\overline R}\sqcup M_{R(J)}.
\]
Now let \(X\) be the exterior of the ribbon disk $D\subset B^4$ for \(\overline R\). The normal framing of the disk restricts to the zero framing of $\overline{R}$. Therefore \(\partial X=M_{\overline R}\). Glue \(X\) to  \(E\) via the boundary component of \(-M_{\overline R}\) to obtain the cobordism \(W\) from \(M_J\) to \(M_{R(J)}\).

It remains to check the ribbon condition. A ribbon disk has only minima and bands (index-one critical points) in its ribbon presentation.  Its exterior has a handle decomposition with one zero-handle and only one- and two-handles. The solid-torus gluing in the  construction of $E$ can be implemented by a round one-handle, which splits into an ordinary one-handle connecting the two pieces and an ordinary two-handle identifying their core circles. The connecting one-handle cancels the zero-handle of $X$. Relative to $M_J$, only one- and two-handles remain. Hence \(W\) is ribbon in the direction \(M_J\to M_{R(J)}\).
\end{proof}

\begin{proof}[Proof of Proposition \ref{integral-example}] We first prove ribbon-minimality. Suppose \(H\le_h A\#(-B)\). Since \(A\) and \(B\) are fibered, so are \(-B\) and
\(A\#(-B)\). Lemma~\ref{lem:fibered-predecessor} then implies
that \(H\) is fibered. By \cite[Theorem 1.13]{AR26}, there are $C_A$ and $C_B$ such that  \(C_A\le_h A\) and \(C_{B}\le_h -B\) and the prime-factor list of \(C_A\#C_{B}\) consists of the prime factors of \(H\), together with some pairs\[
D_1,-D_1,\ldots,D_k,-D_k,
\]
where \(-D_i\) denotes the reversed mirror of \(D_i\). The \(\le_h\)-minimality of \(A\) and \(-B\) gives \(C_A\cong A\) and \(C_{B}\cong -B\). Since $A$ and $B$ are prime, the prime-factor list of \(C_A\#C_{B}\) is exactly \(A,-B\). These cannot cancel as a reversed-mirror pair, since that would imply \(A\cong B\), contrary to their different genera. Therefore no factors cancel, and \(H\cong A\#(-B)\). This proves that \(K=A\#(-B)\) is \(\le_h\)-minimal, hence ribbon-minimal.

To show that \(M_K\) is not minimal, modify \(P\) in a ball: replace one unknotted arc of the pattern by a knotted arc whose closure is \(-B\). Call the resulting pattern \(R=P\#_{\mathrm{loc}}(-B)\). Then
\[
w(R)=w(P)=1,\qquad
R(J)=P(J)\#(-B)=K,\qquad
R(U)=B\#(-B).
\]
The knot \(B\#(-B)\) has its standard ribbon disk. Lemma \ref{ribbon-satellite} gives a ribbon integral homology cobordism
\[
M_J\le_{\mathbb Z}M_K.
\]
The infinite cyclic covers satisfy
\[
\dim_{\mathbb Q}H_1(\widetilde M_J;\mathbb Q)=2g(J)=2,\qquad
\dim_{\mathbb Q}H_1(\widetilde M_K;\mathbb Q)=2g(K)=10.
\]
Thus \(M_J\not\cong M_K\), so \(M_K\) has a distinct integral ribbon predecessor and is not minimal.
\end{proof}

\section{Compression of the monodromy}\label{sec:compression}
In this section, we prove Theorem~\ref{prop:main}. We begin by studying
the rational homology of the infinite cyclic cover of $W$ associated
to a primitive class $\phi\in H^1(W;\mathbb Z)$.
\begin{lemma}\label{lem:cyclic-finite}
Let $W:N\to M$ be a ribbon integral homology cobordism
between connected closed oriented $3$-manifolds. Suppose
$\phi\in H^1(W;\mathbb Z)$ is primitive and $\phi|_M=\phi_M\in H^1(M;\mathbb Z)$ is a fiber class. 
Let \(F_N\) be the fiber of the compatible fibration of \(N\) given by Lemma~\ref{lem:primitive}.
If $X\to W$ is the infinite cyclic cover associated to $\phi$,
then $H_*(X;\mathbb Q)$ is finite-dimensional. Moreover,
\[
H_2(F_N;\mathbb Q)\xrightarrow{\cong}H_2(X;\mathbb Q)
\quad\text{and}\quad
0\to H_1(F_N;\mathbb Q)\to H_1(X;\mathbb Q)
  \to \operatorname{coker}A(t)\to0,
\]
where $A(t)$ is a square matrix over
$R=\mathbb Q[t,t^{-1}]$ with $\det A(1)=\pm1$.
\end{lemma}
\begin{proof}
Since \(W\) is an integral homology cobordism, the restriction \(\phi|_N\) is primitive. Thus the full preimage \(N'\) of \(N\) in \(X\) is connected and homeomorphic to \(F_N\times\mathbb R\).

Since \(W\) has only \(1\)- and \(2\)-handles relative to \(N\) and \(H_*(W,N;\mathbb Z)=0\), the lifted relative handle complex with rational coefficients has the form
\[
0\longrightarrow R^k
\xrightarrow{A(t)}R^k
\longrightarrow0
\]
in degrees \(2\) and \(1\), where \(A(t)\) is the integral Laurent polynomial matrix of Section~\ref{Relative-complex}, viewed over \(R\). Evaluation at \(t=1\) gives the ordinary relative handle matrix of \((W,N)\). Since this integral complex is acyclic, \(A(1)\) is unimodular, so \(\det A(1)=\pm1\).

Set \(D(t)=\det A(t)\). Since \(D(1)\ne0\), we have \(D(t)\ne0\). The adjugate identity
\[
\operatorname{adj}(A(t))A(t)
=A(t)\operatorname{adj}(A(t))=D(t)I
\]
shows that \(A(t)\) is injective and that \(D(t)\) annihilates \(\operatorname{coker}A(t)\).

Furthermore, \(R/(D(t))\) is finite-dimensional over \(\mathbb Q\). After multiplying \(D(t)\) by a power of \(t\), we may write
\[
D(t)=a_0+a_1t+\cdots+a_dt^d,
\qquad a_0a_d\ne0.
\]
If \(d>0\), both \(t^d\) and \(t^{-1}\) can be expressed modulo \(D(t)\) as linear combinations of \(1,t,\ldots,t^{d-1}\). If \(d=0\), the quotient is zero. Since \(\operatorname{coker}A(t)\) is generated by at most \(k\) elements over \(R/(D(t))\), it is finite-dimensional over \(\mathbb Q\).

Consequently,
\[
H_2(X,N';\mathbb Q)=0,
\qquad
H_1(X,N';\mathbb Q)
=\operatorname{coker}A(t).
\]
The long exact sequence of the pair \((X,N')\), together with the connectedness of \(X\) and \(N'\), gives the asserted isomorphism and short exact sequence. Since \(N'\simeq F_N\) has finite-dimensional homology and the relative homology is finite-dimensional in every degree, the same holds for \(X\).
\end{proof}
\begin{proof}[Proof of Theorem~\ref{prop:main}]
\noindent\textbf{Step 1. Duality on the infinite cyclic cover.}
By Lemma~\ref{lem:primitive}, the class \(\phi_M\in H^1(M;\mathbb Z)\) defined by \(f_M\) extends to a class \(\phi\in H^1(W;\mathbb Z)\) whose restriction to \(N\) is the primitive fiber class \(\phi_N\) defined by \(f_N\). Since \(\phi\) is primitive, evaluation on loops defines an epimorphism
\[
\phi:\pi_1(W)\longrightarrow\mathbb Z.
\] 
Let \(p:X=W_\phi\to W\) be the associated infinite cyclic cover. Since \(\phi_M\) and \(\phi_N\) are primitive fibered classes, the full preimages \(M'\) and \(N'\) are connected and satisfy
\[
M'\cong F_M\times\mathbb R,\qquad N'\cong F_N\times\mathbb R.
\]
Choose a slice in each product and put $A=F_M$, $B=F_N$, $Y=A\sqcup B$. The inclusion \(Y\hookrightarrow\partial X\) is a homotopy
equivalence and induces isomorphisms on relative homology
and cohomology for the pairs \((X,Y)\) and \((X,\partial X)\),
as well as for the pairs \((Y,B)\) and \((\partial X,B)\),
and similarly with \(A\) in place of \(B\).
We use these identifications throughout the proof.

By Lemma~\ref{lem:cyclic-finite}, $H_*(X;\mathbb Q)$
is finite-dimensional, $H_3(X;\mathbb Q)=0$, and the inclusion
induces an isomorphism
\[
H_2(B;\mathbb Q)\xrightarrow{\cong}H_2(X;\mathbb Q).
\]

Orient $F_M$ and $F_N$ compatibly with the fibering classes.
The class $[F_M]-[F_N]$ maps to zero in $H_2(W;\mathbb Q)$,
since it is the boundary of the Poincar\'e dual of $\phi$ in
$H_3(W,\partial W;\mathbb Q)$.

The deck generator fixes $[B]$ in $H_2(X;\mathbb Q)$ and hence acts
trivially on $H_2(X;\mathbb Q)$. The cyclic-cover exact sequence
\[
H_2(X;\mathbb Q)\xrightarrow{t_*-1}H_2(X;\mathbb Q)
\longrightarrow H_2(W;\mathbb Q)
\]
therefore shows that the map induced by the covering projection
is injective. Since $[A]-[B]$ maps to zero in $H_2(W;\mathbb Q)$,
we obtain $[A]=[B]$ in $H_2(X;\mathbb Q)$.
The exact sequence of $(X,Y)$ now identifies $H_3(X,Y;\mathbb Q)$
with the line in $H_2(Y;\mathbb Q)$ spanned by $[A]-[B]$.
Let $z$ be the unique class whose image under the boundary
homomorphism is $[A]-[B]$.

By Lemma~\ref{lem:cyclic-finite}, $H_*(X;\mathbb Q)$ is finite-dimensional.
Thus there is  a
perfect cup-product pairing by \cite[Assertion~9]{M68}:
\[
H^k(X;\mathbb Q)\otimes H^{3-k}(X,\partial X;\mathbb Q)
\longrightarrow H^3(X,\partial X;\mathbb Q)\cong\mathbb Q.
\]
Evaluating the pairing on the class
$z\in H_3(X,\partial X;\mathbb Q)$ constructed above gives, by the
universal coefficient theorem, the cap-product isomorphisms
\[
H^k(X;\mathbb Q)\xrightarrow{\;\cap z\;}
H_{3-k}(X,\partial X;\mathbb Q)
\]
and
\[
H^k(X,\partial X;\mathbb Q)\xrightarrow{\;\cap z\;}
H_{3-k}(X;\mathbb Q).
\]
Moreover, since $\partial z=[A]-[B]$, cap product with $\partial z$
induces surface duality on the two components of $\partial X$,
with opposite signs
\[
H^k(A;\mathbb Q)\xrightarrow{\ \cap[A]\ }H_{2-k}(A;\mathbb Q)
\]
and
\[
H^k(B;\mathbb Q)\xrightarrow{\ \cap(-[B])\ }H_{2-k}(B;\mathbb Q).
\]

To obtain the mixed duality isomorphisms, compare the exact
sequences of the pair $(X,A)$ and the triple
$B\subset\partial X\subset X$.
Using $H_*(\partial X,B;\mathbb Q)\cong H_*(A;\mathbb Q)$,
we obtain the diagram
\[
\setlength{\arraycolsep}{2pt}
\begin{array}{@{}ccccccccc@{}}
H^{k-1}(X;\mathbb Q)&\to&
H^{k-1}(A;\mathbb Q)&\to&
H^k(X,A;\mathbb Q)&\to&
H^k(X;\mathbb Q)&\to&
H^k(A;\mathbb Q)
\\
\downarrow&&\downarrow&&\downarrow&&\downarrow&&\downarrow
\\
H_{4-k}(X,\partial X;\mathbb Q)&\to&
H_{3-k}(\partial X,B;\mathbb Q)&\to&
H_{3-k}(X,B;\mathbb Q)&\to&
H_{3-k}(X,\partial X;\mathbb Q)&\to&
H_{2-k}(\partial X,B;\mathbb Q).
\end{array}
\]
The vertical maps are induced by cap product with $z$ or
$\partial z$. By naturality and the cap-product boundary formula,
the diagram commutes up to signs. The four outer vertical maps
are isomorphisms by the preceding duality statements.
The five lemma therefore gives
\[
H^k(X,A;\mathbb Q)\xrightarrow{\;\cong\;}
H_{3-k}(X,B;\mathbb Q).
\]
Interchanging $A$ and $B$ gives
\[
H^k(X,B;\mathbb Q)\xrightarrow{\;\cong\;}
H_{3-k}(X,A;\mathbb Q).
\]
Thus $(X;A,B)$ satisfies rational three-dimensional duality,
with $z$ as its fundamental class. In the terminology of
\cite[Sec.~3]{CG83}, $(X;A,B)$ is therefore a
$3$-dimensional $\mathbb Q$-duality triad.

\medskip
\noindent\textbf{Step 2. The geometric kernel and a compression body.}
Set $G=\pi_1(X)$ and $Q=G/G_\omega$, where
\[
G_\omega=\bigcap_{n\geq1}\gamma_n^{\mathbb Q}(G).
\]
Let \(j_M:\pi_1(F_M)\to G\) and \(j_N:\pi_1(F_N)\to G\) be the homomorphisms induced by the inclusions of the lifted fibers.
Since $W$ is ribbon, the inclusion $i_M:M\hookrightarrow W$
induces a surjection on fundamental groups. Moreover, we have the
commutative diagram with exact rows
\[
\begin{array}{ccccccccc}
1&\to&\pi_1(F_M)&\to&\pi_1(M)&\xrightarrow{\phi_M}&\mathbb Z&\to&1\\
&&\downarrow j_M&&\downarrow (i_M)_*&&\Vert\\
1&\to&G&\to&\pi_1(W)&\xrightarrow{\phi}&\mathbb Z&\to&1.
\end{array}
\]
By Step 1, \((X;A,B)\) is a \(3\)-dimensional \(\mathbb Q\)-duality triad. Applying \cite[Theorem 4.6]{CG83}, we conclude that
\[
K=\ker\bigl(\pi_1(A)\to Q\bigr)
\]
is normally generated by finitely many pairwise disjoint simple closed curves \(u_1,\ldots,u_m\) on \(A\). 
Note that the group $G_\omega$ in \cite{CG83} is defined as $G_\omega=\cap_{n\geq1}\{g\in G:g-1\in I^n\}$ where 
\[
I=\ker\bigl(\varepsilon:\mathbb Q[G]\to\mathbb Q\bigr),
\qquad
\varepsilon\left(\sum_{g\in G}a_g g\right)=\sum_{g\in G}a_g.
\] 
Here $\mathbb Q[G]$ is the rational group ring.  By the characteristic-zero dimension-subgroup theorem \cite{Q68},
\[
\{g\in G:g-1\in I^n\}=\gamma_n^{\mathbb Q}(G).
\]
Thus, the definition of $G_\omega$  agrees with that of Casson–Gordon \cite{CG83}. Compressing $F_M$ along these curves gives a compression body
$C$ with $\partial_+C=F_M$. Since the corresponding
$2$-handles kill precisely the normal closure of the curves,
\[
\pi_1(C)
\cong \pi_1(F_M)/K
\cong Q.
\]

\medskip
\noindent\textbf{Step 3. Injectivity of the lower-fiber group.}
Set $P=\pi_1(F_N)$. By Lemma~\ref{lem:cyclic-finite} and the
identification $H_1(G;\mathbb Q)\cong H_1(X;\mathbb Q)$, choose
elements $g_1,\ldots,g_s\in G$ whose homology classes form a basis
for a complement of the image of
$H_1(P;\mathbb Q)\to H_1(G;\mathbb Q)$ in $H_1(G;\mathbb Q)$.
Let $F_s$ denote the free group of rank $s$ on generators
$x_1,\ldots,x_s$.

The homomorphism $\rho:P*F_s\to G$ induced by the inclusion-induced
map $P\to G$ and by $x_i\mapsto g_i$ is an isomorphism on
rational $H_1$. It is surjective on rational $H_2$ because
\[
H_2(P;\mathbb Q)\cong H_2(F_N;\mathbb Q)
\xrightarrow{\cong} H_2(X;\mathbb Q)
\twoheadrightarrow H_2(G;\mathbb Q),
\]
where the last arrow is the Hopf surjection of
Section~\ref{homology-groups}.

The canonical retraction $\rho_P:P*F_s\to P$ restricts to the
identity on $P$ and sends $F_s$ to the identity. By functoriality
of the rational lower central series,
\[
P\cap\gamma_n^{\mathbb Q}(P*F_s)=\gamma_n^{\mathbb Q}(P).
\]
Suppose $p\in P$ maps to the identity in $G/G_\omega$.
Then $\rho(p)\in\gamma_n^{\mathbb Q}(G)$ for every $n$.
By Theorem~\ref{Stallings-rational},
\[
p\in\gamma_n^{\mathbb Q}(P*F_s)
\]
for every $n$. Hence
\[
p\in\bigcap_{n\geq1}\gamma_n^{\mathbb Q}(P)=\{1\},
\]
where the last equality follows from the residual
torsion-free nilpotence of the surface group $P$
(see \cite[Corollary~2]{B10}).
Therefore,
\begin{equation}\label{eq:pinject}
P\hookrightarrow Q=G/G_\omega.
\end{equation}

\medskip
\noindent\textbf{Step 4. Identification of the interior boundary.}
Cap each spherical boundary component of $C$ with a $3$-ball
to obtain $\overline C$. By van Kampen's theorem, this induces
an isomorphism $\pi_1(C)\cong\pi_1(\overline C)$.
Write the remaining negative boundary as
\[
\partial_-\overline C=T_1\sqcup\cdots\sqcup T_r,
\qquad g(T_j)\geq1.
\]
The standard $1$-handle description of a compression body shows that
$\overline C$ has the homotopy type of a wedge of the $T_j$ and some
circles. In particular,
\begin{equation}\label{eq:step4-freeproduct}
Q\cong\pi_1(\overline C)
\cong\left(*_{j=1}^r\pi_1(T_j)\right)*F_\ell,
\qquad
H_2(\overline C;\Q)\cong
\bigoplus_{j=1}^r H_2(T_j;\Q).
\end{equation}
Here $F_{\ell}$ denotes the free group of rank $\ell$. The space $\overline C$ is aspherical: a positive-genus closed
surface and a circle are each aspherical, and a wedge of connected
aspherical CW complexes is aspherical. Equivalently,
$\overline C$ is a $K(Q,1)$. The case $r=0$ cannot occur, since it
would make $Q$ a free group, whereas the subgroup
$P=\pi_1(F_N)$  is nonfree (and subgroups of
free groups are free). Indeed, 
$H_2(P;\mathbb Z)\cong\mathbb Z$, whereas the second homology
of a free group vanishes.
$P=\pi_1(F_N)$ is also freely indecomposable, meaning that it cannot
be expressed as a free product of two nontrivial groups
(see \cite[Sec.~III.A, Complement~13]{dH00}).
The Kurosh subgroup theorem
\cite[Complement~II.22]{dH00}
states that every subgroup of a free product decomposes as
a free product of a free group and subgroups of conjugates
of the original factors.

Applying this theorem to the embedding of $P$ in $Q$ from
\eqref{eq:pinject}, and using that $P$ is freely indecomposable
and nonfree, we conclude that $P$ is contained in a conjugate
of one of the surface factors. Thus, for some $k$ and $a\in Q$,
\begin{equation}\label{eq:step4-kurosh}
P\hookrightarrow a\pi_1(T_k)a^{-1}\subseteq Q.
\end{equation}

\smallskip

Let $q:G=\pi_1(X)\twoheadrightarrow Q$. Since
$\overline C$ is a $K(Q,1)$, the homomorphism $q$ is induced by a
continuous map
\[
f:X\longrightarrow\overline C.
\]
The identification $\pi_1(\overline C)\cong Q$ here is the
\emph{natural} one obtained by compressing $F_M$ along the kernel of
$\pi_1(F_M)\to Q$ in Step~2. In particular, the homomorphisms
induced by $f|_{F_M}$ and by the positive-boundary inclusion
$i_+:F_M\hookrightarrow\overline C$ are conjugate. We also use \(i_+\) and \(i_-\) for the homomorphisms on fundamental groups induced by the positive- and negative-boundary inclusions, respectively. As
$\overline C$ is aspherical, these two maps are homotopic.
Thus
\[
f_*[F_M]=(i_+)_*[F_M]=[F_M]
\quad\text{in }H_2(\overline C;\Q).
\]
For the oriented compact $3$-manifold $\overline C$, the boundary of
its relative fundamental class yields
\[
[F_M]=[T_1]+\cdots+[T_r]
\quad\text{in }H_2(\overline C;\Q).
\]
The boundary calculation in Step~1 gives
\begin{equation}\label{eq:fiberclass}
[F_M]=[F_N]\quad\text{in } H_2(X;\Q).
\end{equation}
Applying $f_*$ to \eqref{eq:fiberclass} therefore gives
\begin{equation}\label{eq:step4-homology}
f_*[F_N]=[T_1]+\cdots+[T_r].
\end{equation}

We next use \eqref{eq:step4-kurosh} to determine the left side.
After suitable basepoint choices, it gives a homomorphism
$\psi:\pi_1(F_N)\to\pi_1(T_k)$ whose composite with the
inclusion $\pi_1(T_k)\to Q$ agrees with
$(f|_{F_N})_*$ up to conjugation. Since $T_k$ is a
$K(\pi_1(T_k),1)$, there exists a map
$\eta:F_N\to T_k$ inducing $\psi$. We now have maps
\[
f|_{F_N},\quad i_k\circ \eta:F_N\longrightarrow\overline C,
\qquad i_k:T_k\hookrightarrow\overline C,
\]
which induce conjugate homomorphisms on fundamental groups.
For a $K(Q,1)$ target, unbased homotopy classes of maps from a
connected CW complex correspond to conjugacy classes of
homomorphisms into $Q$. (In a cellular construction, the vanishing
of $\pi_2(\overline C)$ removes the obstruction to extending the
homotopy from the $1$-skeleton across the $2$-cells.) Hence
\begin{equation}\label{eq:step4-factor}
f|_{F_N}\simeq i_k\circ \eta.
\end{equation}
This is a factorization \emph{up to homotopy}; equality of the
induced $\pi_1$ maps alone would not imply it if $\overline C$
were not aspherical.

Let $d=\deg(\eta)\in\mathbb Z$. Equation \eqref{eq:step4-factor}
gives
\begin{equation}\label{eq:step4-degree}
f_*[F_N]=(i_k)_*\eta_*[F_N]=d[T_k].
\end{equation}
Combining \eqref{eq:step4-homology} and
\eqref{eq:step4-degree} yields
\[
d[T_k]=[T_1]+\cdots+[T_r].
\]
By \eqref{eq:step4-freeproduct}, the classes $[T_j]$ are linearly
independent in $H_2(\overline C;\Q)$. Thus there can be only one
negative-boundary component, and its coefficient must be $1$:
\begin{equation}\label{eq:step4-r-one}
r=1,\qquad d=1.
\end{equation}

The map \(\eta:F_N\to T_1\) has degree \(1\) and is injective on fundamental groups by \(\eqref{eq:pinject}\) and \(\eqref{eq:step4-kurosh}\).
To prove surjectivity, let
\[
\pi:T_1'\to T_1
\]
be the covering corresponding to the subgroup \(\eta_*(\pi_1(F_N))\). By the lifting criterion, \(\eta\) lifts to a map \(\widehat \eta:F_N\to T_1'\) satisfying
\[
\eta=\pi\circ\widehat \eta.
\]
If \(\pi\) has infinitely many sheets, then \(T_1'\) is noncompact, so
\[
H_2(T_1';\mathbb Z)=0.
\]
Since \(\eta\) factors through \(T_1'\), this contradicts \(\deg(\eta)=1\).
Thus \(\pi\) has finite degree \(m\geq1\). By multiplicativity of degree,
\[
1=\deg(\eta)=m\deg(\widehat \eta).
\]
Since \(\deg(\widehat \eta)\) is an integer, \(m=1\). Hence
\[
\eta_*(\pi_1(F_N))=\pi_1(T_1),
\]
so \(\eta_*\) is an isomorphism.
Since both surfaces are aspherical and \(\eta_*\) is an isomorphism,
\(\eta\) is a homotopy equivalence. As \(\eta\) preserves
orientation, the Dehn--Nielsen--Baer theorem
\cite[Theorem~8.1]{FM12} implies that \(\eta\) is homotopic to an
orientation-preserving homeomorphism when the genus is at least two.
For genus one, the same conclusion follows from
\(\operatorname{Mod}^+(T^2)\cong SL(2,\mathbb Z)\). Hence
\[
\boxed{\partial_-\overline C=T_1\cong F_N.}
\]
We henceforth replace $C$ by $\overline C$. This does not change
$\pi_1(C)$ or its positive boundary. It also causes no problem for
monodromy extensions: a homeomorphism that extends over the original
compression body permutes any spherical boundary components and
extends over the added $3$-balls.

\medskip
\noindent\textbf{Step 5. Invariance of the compression kernel.}
Recall the homomorphisms \(j_M\) and \(j_N\) from Step~2. Let
$q:G\twoheadrightarrow Q$ be the quotient map. These homomorphisms
are understood up to conjugation, as basepoints and connecting
paths have not been fixed. Put
\[
K=\ker\bigl(q\circ j_M:\pi_1(F_M)\to Q\bigr).
\]
By Step~2, $K$ is the normal closure of the compression curves
and is the kernel of the inclusion-induced map
$i_+:\pi_1(F_M)\twoheadrightarrow\pi_1(C)$ under the identification
$\pi_1(C)\cong Q$.

Let $t:X\to X$ be the deck generator of Section~\ref{sec:fibers}.
With the product coordinates used there, its restriction to the
lifted boundary over $M$ is
\[
t(x,s)=(h_M^{-1}(x),s+1).
\]
Consequently, on fundamental groups,
\[
t_*\circ j_M\ \sim\ j_M\circ(h_M)_*^{-1},
\]
where $\sim$ denotes equality up to conjugation.

The rational lower central series is preserved by every
automorphism of $G$. Hence $G_\omega$
is characteristic in $G$. Thus $t_*$ descends to an automorphism
$\overline t_*$ of $Q$, satisfying, up to conjugation,
\[
q\circ t_*=\overline t_*\circ q.
\]
Combining these relations gives
\begin{equation}\label{eq:step5-upper-equivariance}
q\circ j_M\circ(h_M)_*^{-1}
\ \sim\ \overline t_*\circ q\circ j_M.
\end{equation}
Since automorphisms and conjugations preserve the identity,
we obtain
\[
(h_M)_*^{-1}(K)\subseteq K.
\]
Applying the same argument to $t^{-1}$ gives the reverse
invariance. Therefore
\begin{equation}\label{eq:step5-invariant}
(h_M)_*(K)=K.
\end{equation}

\medskip
\noindent\textbf{Step 6. Extension and identification of the
lower-boundary monodromy.}
We now explain  why invariance of $K$ produces an
extension and why its restriction to the lower boundary agrees
with the monodromy of $N$. Throughout this step, the compression
body and natural isomorphism $\pi_1(C)\cong Q$ are those
constructed in Step~2. In Step~4 we capped all possible
spherical negative-boundary components and obtained a single
positive-genus component $T_1=\partial_-C$, with an
orientation-preserving homeomorphism $\eta:F_N\to T_1$ representing the
homotopy class constructed there.

\smallskip
\noindent\emph{(a) Extend the upper monodromy.}
By 
\cite[Lemma~5.2]{CG83}, the homeomorphism
$h_M:F_M\to F_M$ extends over $C$ if and only if it preserves
the kernel
\[
K=\ker\bigl(i_+:\pi_1(F_M)\to\pi_1(C)\bigr).
\]
By \eqref{eq:step5-invariant}, we have $(h_M)_*(K)=K$.
Hence $h_M$ extends to an orientation-preserving homeomorphism
\begin{equation}\label{eq:step6-extension}
\Phi:C\to C,\qquad \Phi|_{F_M}=h_M.
\end{equation}

\smallskip
\noindent\emph{(b) Identify the action on $Q$.}
The inclusion $i_+:\pi_1(F_M)\twoheadrightarrow\pi_1(C)\cong Q$
is surjective for a compression body. Since $\Phi$ extends
$h_M$, the induced homomorphisms obey
\[
\Phi_*^{-1}\circ i_+
\sim i_+\circ(h_M)_*^{-1}.
\]
On the other hand, under the natural identification in Step~2,
$i_+=q\circ j_M$, so equation~\eqref{eq:step5-upper-equivariance}
gives 
\[
\overline t_*\circ i_+
\sim i_+\circ(h_M)_*^{-1}.
\]
Surjectivity of $i_+$ implies that the two induced outer
automorphisms of $Q$ agree:
\begin{equation}\label{eq:step6-outerQ}
 [\Phi_*^{-1}]=[\overline t_*]\qquad\text{in }\operatorname{Out}(Q).
\end{equation}
The equality is understood in \(\operatorname{Out}(Q)\) because changes of basepoints induce conjugations.

\smallskip
\noindent\emph{(c) Compare the actions on the lower surface group.}
Let $i_-:\pi_1(T_1)\hookrightarrow Q$ be the inclusion. By Step~4, 
\begin{equation}\label{eq:step6-freefactor}
 Q\cong\pi_1(T_1)*F_\ell.
\end{equation}
The map $\eta:F_N\to T_1$ from Step~4 was constructed so that the
inclusion of the lower lifted fiber into $Q$ factors through $T_1$.
More precisely,
\begin{equation}\label{eq:step6-lower-identification}
 q\circ j_N\ \sim\ i_-\circ \eta_*
 \qquad\text{as homomorphisms into }Q.
\end{equation}
Because $T_1$ is the only negative-boundary component, $\Phi$ maps
$T_1$ to itself. Set $\varphi_{T_1}=\Phi|_{T_1}$.

Under the identification \(N'\cong F_N\times\mathbb R\), the deck transformation restricts to
\[
t(x,s)=(h_N^{-1}(x),s+1).
\]
The same argument as in
Step~5 gives
\[
t_*\circ j_N\sim j_N\circ(h_N)_*^{-1}.
\]
Composing $q\circ t_*=\overline t_*\circ q$ with $j_N$ yields
\[
\overline t_*\circ q\circ j_N
=q\circ t_*\circ j_N
\sim q\circ j_N\circ(h_N)_*^{-1}.
\]
Consequently,
\begin{equation}\label{eq:step6-lower-deck}
 \overline t_*\circ(q\circ j_N)
 \ \sim\ (q\circ j_N)\circ(h_N)_*^{-1}.
\end{equation}
As $\Phi(T_1)=T_1$, the inclusion $i_-$ satisfies
\begin{equation}\label{eq:step6-lower-phi}
 \Phi_*^{-1}\circ i_-\ \sim\ i_-\circ(\varphi_{T_1})_*^{-1}.
\end{equation}
Combining equations~\eqref{eq:step6-outerQ},
\eqref{eq:step6-lower-identification},
\eqref{eq:step6-lower-deck}, and
\eqref{eq:step6-lower-phi} we have:
\begin{equation}\label{eq:step6-conjugacyQ}
 i_-\circ(\varphi_{T_1})_*^{-1}\circ \eta_*
 \ \sim\ i_-\circ \eta_*\circ(h_N)_*^{-1}.
\end{equation}
Composing with \(\Phi_*\) on the left and \((h_N)_*\) on the right shows that the following
homomorphisms from $\pi_1(F_N)$ into $Q$ are conjugate:
\begin{equation}\label{eq:step6-conjugacy-final}
i_-\circ(\varphi_{T_1})_*\circ \eta_*
\sim i_-\circ \eta_*\circ(h_N)_*.
\end{equation}

\smallskip
\noindent\emph{(d) Remove the conjugation ambiguity in $Q$.}
It is not enough merely to cancel $i_-$ in
\eqref{eq:step6-conjugacy-final}, because the conjugating element might
initially lie in all of $Q$. Here the free-product structure is
needed. Let $P_-=i_-(\pi_1(T_1))\le Q$. A free factor is
self-normalizing in a free product:
\begin{equation}\label{eq:step6-normalizer}
 N_Q(P_-)=P_-.
\end{equation}
This is immediate from the normal form for reduced words in
$P_-*F_\ell$ (and is tautological if $\ell=0$). Both sides of
\eqref{eq:step6-conjugacy-final} map $\pi_1(F_N)$ isomorphically onto
$P_-$, because $\eta_*$ and the two monodromy maps are isomorphisms.
Thus any conjugating element must normalize $P_-$ and hence lie in
$P_-$ itself. Since $i_-$ is injective, we may cancel it up to
conjugation \emph{inside} $\pi_1(T_1)$:
\begin{equation}\label{eq:step6-outerT}
 [ (\varphi_{T_1})_* ]
 = [ \eta_*\circ(h_N)_*\circ \eta_*^{-1} ]
 \qquad\text{in }\operatorname{Out}(\pi_1(T_1)).
\end{equation}

\smallskip
\noindent\emph{(e) Pass from outer automorphisms to isotopy.}
For a closed oriented surface of genus at least two, the
Dehn--Nielsen--Baer theorem  \cite[Theorem~8.1]{FM12} identifies its orientation-preserving
mapping-class group with the corresponding subgroup of
$\operatorname{Out}(\pi_1(T_1))$. For a torus the analogous
identification is $\operatorname{Mod}^+(T^2)\cong SL(2,\mathbb Z)
=\operatorname{Out}^{+}(\mathbb Z^2)$.
Therefore the orientation-preserving homeomorphisms $\varphi_{T_1}$
and $\eta h_N\eta^{-1}$ that induce the same outer automorphism in
\eqref{eq:step6-outerT} are isotopic. We conclude that
\begin{equation}\label{eq:step6-monodromy}
 \boxed{
 \Phi|_{\partial_-C}\simeq_{\mathrm{isotopy}}
 \eta\circ h_N\circ \eta^{-1}.
 }
\end{equation}
Extending the isotopy over a collar of $\partial_-C$,
we may modify $\Phi$ by an isotopy relative to $\partial_+C$
so that
\[
\Phi|_{\partial_-C}=\eta\circ h_N\circ \eta^{-1}.
\]
Identifying $\partial_-C$ with $F_N$ via $\eta$
together with~\eqref{eq:step6-extension} completes
the proof.
\end{proof}

\begin{proof}[Proof of Corollary~\ref{cor:finite}]
Fix a closed connected oriented fibered \(3\)-manifold \(M\). Choose a fibration with fiber \(F_M\) and monodromy \(h_M\).
Let \(N\) be any predecessor of \(M\), and choose a ribbon integral homology cobordism \(W:N\to M\). By Lemma \(\ref{lem:primitive}\), \(N\) admits a compatible fibration with fiber \(F_N\) and monodromy \(h_N\).
If \(F_N=S^2\), then \(N\cong S^2\times S^1\), since every orientation-preserving homeomorphism of \(S^2\) is isotopic to the identity.
If \(F_M=S^2\), the infinite cyclic cover \(M'\) of \(M\) is \(S^2\times\mathbb R\). Since \(W\) has only \(2\)- and \(3\)-handles relative to \(M\), the associated infinite cyclic cover \(X\) is simply connected. Lemma \(\ref{lem:cyclic-finite}\) gives
\[
H_1(F_N;\mathbb Q)\hookrightarrow H_1(X;\mathbb Q)=0.
\]
Thus \(H_1(F_N;\mathbb Q)=0\), and since \(F_N\) is a closed connected oriented surface, \(F_N\cong S^2\).

We may therefore assume that both fibers have positive genus. By Theorem \(\ref{prop:main}\), \(h_M\) compresses to \(h_N\). By \(\cite[\mathrm{Corollary}\ 1.10]{AR26}\),  there are only finitely many such monodromies \(h_N\) up to isotopy and conjugation. Isotopy and conjugation preserve the homeomorphism type of
the mapping torus, so these yield finitely many homeomorphism types, each with at most two
orientations. Together with the sphere case, this proves the claim.
\end{proof}

\Addresses
\end{document}